\documentclass[11pt]{amsart}
\usepackage[T1]{fontenc}
\usepackage[english]{babel}
\usepackage{microtype}
\usepackage{graphicx,marginnote}
\makeatletter
\newcommand{\leanref}[1]{\leavevmode\begingroup
  \@twosidefalse
  \setlength{\marginparsep}{9pt}\setlength{\marginparwidth}{40pt}%
  \renewcommand*{\raggedrightmarginnote}{\raggedright}%
  \marginnote{\href{https://github.com/dlear1989/EASLean/blob/8e9037943a81aa699812ed973ba84c23546b3c2c/#1}{\raisebox{-2pt}{\includegraphics[width=35pt]{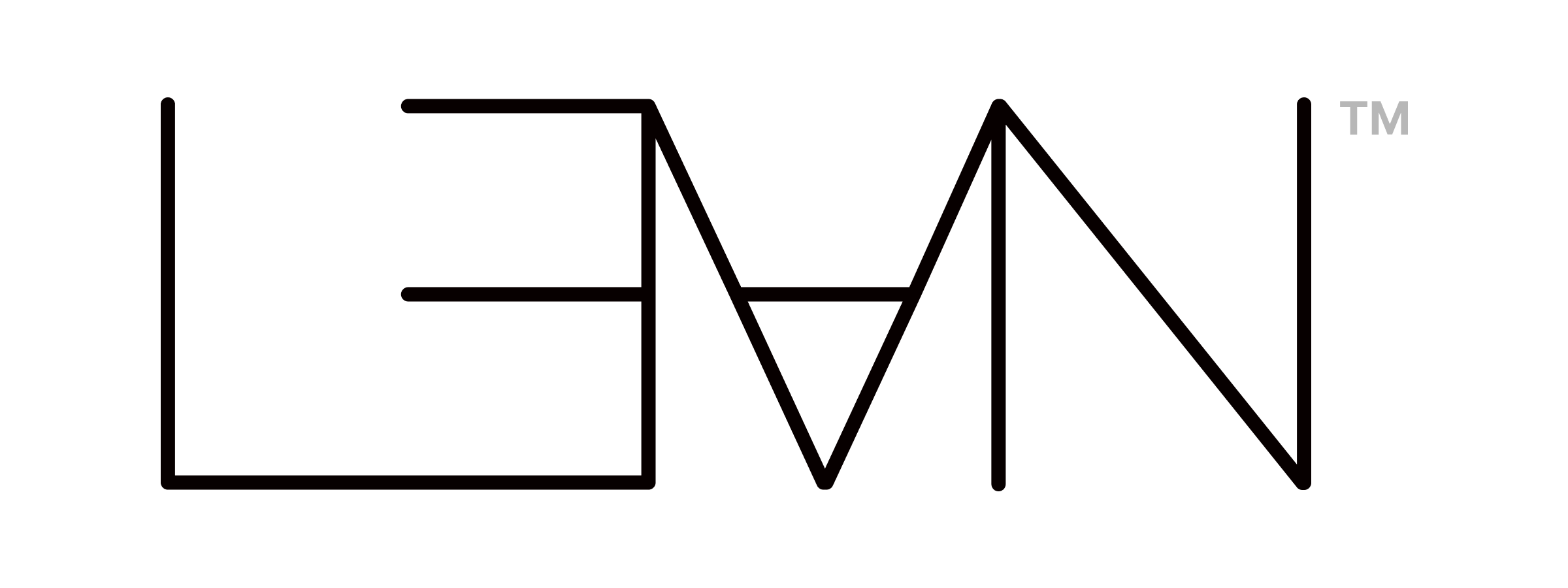}}}}%
  \endgroup\ignorespaces}
\makeatother
\usepackage{amsmath,amssymb,amsthm}
\usepackage[margin=1in]{geometry}
\usepackage[colorlinks=true,linkcolor=blue!55!black,citecolor=blue!55!black,
urlcolor=blue!55!black]{hyperref}
\usepackage{xcolor}

\newtheorem{theorem}{Theorem}[section]
\newtheorem{lemma}[theorem]{Lemma}

\newtheorem{corollary}[theorem]{Corollary}
\theoremstyle{remark}
\newtheorem{remark}[theorem]{Remark}

\newcommand{\R}{\mathbb R}

\title[Finite-time breakdown for Euler--alignment]
{Finite-Time Breakdown for the Multidimensional
Euler--Alignment System with Weakly Singular Kernels}
\author{Daniel Lear}
\address{Universidad de Cantabria, Santander, Spain}
\email{daniel.lear@unican.es}
\date{}
\hypersetup{pdftitle={Finite-Time Breakdown for the Multidimensional Euler-Alignment System with Weakly Singular Kernels},pdfauthor={Daniel Lear}}
\begin{document}
\begin{abstract}
We study the Euler--alignment system on $\R^n$, $n\ge2$, with
communication kernel $|x|^{-\sigma}$ throughout the locally
integrable range $0<\sigma<n$. We prove local existence and
uniqueness in Sobolev spaces and show that the solution can be
continued as long as $\|\nabla u\|_{L^\infty}$ remains integrable
in time.

Under symmetry assumptions on the initial data, we show that
sufficiently strong compression at the origin in one coordinate
direction leads to finite-time breakdown, provided the initial
velocity points outward in the remaining coordinate directions.
We give an explicit upper bound on the lifespan and construct
smooth, genuinely multidimensional examples with strictly positive
density and finite mass. We have formalized the main results
in the Lean proof assistant.
\end{abstract}
\maketitle
\enlargethispage{3pt}

\setcounter{tocdepth}{1}
\tableofcontents

\section{Introduction and statement of main results}
\label{sec:introduction}

\subsection{The Euler--alignment system}

The Euler--alignment system is a hydrodynamic model for flocking
in which agents adjust their velocities in response to those of
other agents. It originates in the particle model of Cucker and
Smale~\cite{CuckerSmale}; see Ha and Tadmor~\cite{HaTadmor}
for a hydrodynamic description. At the continuum level, alignment
reduces velocity differences, while transport can amplify
compression. We study this competition for communication kernels
that are singular but locally integrable.

We consider the pressureless Euler--alignment system
\begin{equation}\label{eq:local-EA-full}
\begin{cases}
\partial_t\rho+\nabla\cdot(\rho u)=0,\\
\partial_tu+u\cdot\nabla u=A_\sigma[\rho,u],
\end{cases}
\qquad x\in\R^n,
\end{equation}
where $\rho\ge0$ is the density, $u\in\R^n$ is the velocity, and
\begin{equation}\label{eq:alignment}
A_\sigma[\rho,u](x,t)
=\int_{\R^n}\frac{u(y,t)-u(x,t)}{|x-y|^\sigma}
\rho(y,t)\,dy.
\end{equation}
Throughout the paper, $n\ge2$ and $0<\sigma<n$. We denote the
initial data by $(\mathring\rho,\mathring u)$ and write
$K(x)=|x|^{-\sigma}$. The kernel is singular but locally integrable. Its decay at
infinity ensures that, for bounded velocities and densities of
finite mass, the far-field contribution 
is finite.

We establish local existence and a continuation criterion in
Sobolev spaces, and give a sufficient condition for finite-time
breakdown throughout the range $0<\sigma<n$. The local theory
allows vacuum, and the breakdown examples have strictly positive
initial density on $\R^n$.

\subsection{Main results}

Our first result establishes local existence and uniqueness
and gives a continuation criterion in terms of the velocity gradient.

\begin{theorem}\label{thm:local-full-range}\leanref{Joint/Joint436.lean\#L80}
Let $m>n/2+1$ be an integer and suppose that
\[
0\le \mathring\rho\in H^m\cap W^{1,1},
\qquad
\mathring u\in L^\infty\cap\dot H^{m+1}.
\]
For some $T>0$ depending only on $n,m,\sigma$ and upper bounds
for the initial norms, \eqref{eq:local-EA-full} admits a unique
classical solution with these initial data in the class
\begin{equation}\label{eq:local-class-full}
\rho\in C([0,T];H^m\cap W^{1,1}),
\qquad
u\in C([0,T];L^\infty\cap\dot H^{m+1}).
\end{equation}
If its maximal existence time $T_*$ is finite, then
\begin{equation}\label{eq:continuation-full}
\int_0^{T_*}\|\nabla u(t)\|_{L^\infty}\,dt=\infty.
\end{equation}
\end{theorem}

The homogeneous velocity space allows for the slow decay at
infinity that the alignment term can generate. For the density,
the assumption $\mathring\rho\in W^{1,1}$ ensures finite mass
and provides the $L^1$ bound on $\nabla\mathring\rho$ used in
the uniqueness proof.

Our second result gives a pointwise sufficient condition for
finite-time breakdown. 

\begin{theorem}\label{thm:pointwise}\leanref{Joint/Joint436.lean\#L49}
Let the initial data satisfy the assumptions of
Theorem~\ref{thm:local-full-range}. Suppose that $\mathring\rho$
is even in every coordinate, and that $\mathring u_i$ is odd
in $x_i$ and even in each $x_j$, $j\ne i$. Assume also that
\begin{equation}\label{eq:outward-data}
x_j\mathring u_j(x)\ge0,
\qquad x\in\R^n,\quad j=2,\ldots,n.
\end{equation}
If
\begin{equation}\label{eq:initial-condition}
\partial_1\mathring u_1(0)+(K*\mathring\rho)(0)<0,
\end{equation}
then the maximal lifespan of the solution satisfies
\begin{equation}\label{eq:lifespan}
T_*\le
-\left(\partial_1\mathring u_1(0)+(K*\mathring\rho)(0)\right)^{-1}.
\end{equation}
In particular, $T_*<\infty$ and
\[
\int_0^{T_*}\|\nabla u(t)\|_{L^\infty}\,dt=\infty,
\qquad
\sup_{0\le t<T_*}\|u(t)\|_{L^\infty}
\le\|\mathring u\|_{L^\infty}.
\]
\end{theorem}

Under the stated symmetry and sign assumptions, the breakdown condition depends on the initial velocity only through $\partial_1\mathring u_1(0)$. In particular,
$\mathring u_1$ may change sign in the half-space $\{x_1>0\}$.
In Section~\ref{sec:breakdown}, we give an example of smooth,
rapidly decreasing initial data with strictly positive density
that satisfy the criterion.

\subsection{Relation to previous work}

The regularity of the communication kernel near the origin and
the spatial dimension both play an important role in the
well-posedness and breakdown theory for Euler--alignment.
For an overview of the hydrodynamic theory of alignment,
we refer to Shvydkoy~\cite{ShvydkoyBook}.

\textbullet\ \underline{Regular kernels:}
Tadmor and Tan~\cite{TadmorTan} studied critical thresholds for
Euler--alignment in one and two dimensions. In one dimension,
Carrillo, Choi, Tadmor, and Tan~\cite{CCTT} obtained a sharp
criterion: solutions remain smooth if
$e_0=\partial_x\mathring u+K*\mathring\rho$ is nonnegative
everywhere and break down in finite time if $e_0$ is negative
somewhere.

In several dimensions, Lear and Shvydkoy~\cite{LearShvydkoySmooth}
obtained an analogous threshold for unidirectional flows. When
the velocity is parallel to the first coordinate axis, the
relevant quantity is $\partial_1u_1+K*\rho$.
For unidirectional flows with a bounded Lipschitz communication
kernel, Adeleke and Leslie~\cite{AdelekeLeslie} proved existence,
uniqueness and stability in a class of entropy solutions.
Sufficient
conditions for global regularity were obtained by He and
Tadmor~\cite{HeTadmor} in two dimensions and by Tan~\cite{TanRadial}
for radially symmetric flows. In arbitrary dimension,
Tadmor~\cite{TadmorEntropy} established global regularity under
a threshold condition combining the smallest eigenvalue of the
symmetric part of the initial velocity gradient with a lower
bound on the alignment strength, together with a smallness
condition on the initial velocity oscillation. Choi and
Tadmor~\cite{ChoiTadmor} studied finite-time breakdown through
the loss of invertibility of the Lagrangian flow. They obtained
an exact criterion for constant kernels and sufficient conditions
for nonconstant kernels in $W^{1,\infty}$.
Menci and Papi~\cite[Theorem~3]{MenciPapi} obtained a quantitative
breakdown criterion for Euler--alignment with diffusive chemotaxis
and a bounded Lipschitz communication kernel. Their argument tracks
the divergence along a characteristic and assumes a sign condition
on the velocity gradient along that trajectory. Here we track
a single diagonal entry of the velocity gradient at the origin,
corrected by the alignment potential. In particular, the Gaussian
data in \eqref{eq:Gaussian} can satisfy our breakdown criterion
even when $\nabla\cdot\mathring u(0)>0$.

\textbullet\ \underline{ Weakly singular kernels:}
In one dimension, Tan~\cite{Tan} studied the threshold problem
for singular, locally integrable kernels. Negativity of $e_0$
at a point still implies finite-time breakdown, while the case
in which $e_0$ is nonnegative and vanishes somewhere requires
a separate analysis. Leslie~\cite{LeslieTrajectories} studied
the problem in a formulation that allows the velocity to be
defined only on the density support and refined the conditions
for global existence in this borderline case.

In several dimensions, Choi and Jung~\cite{ChoiJung} considered
the same kernels as in the present work, namely
$K(x)=|x|^{-\sigma}$ with $0<\sigma<n$. For bounded, compactly
supported initial densities, they obtained global existence and
uniqueness under a condition on the initial velocity diameter
and a smallness assumption on the $W^{1,\infty}$ norm of the
initial velocity on a ball containing the support.
Theorem~\ref{thm:local-full-range} gives a local classical theory
for data of arbitrary size and allows densities with unbounded
support. For the breakdown result, we study $\partial_1u_1+K*\rho$ at
the origin. The remaining velocity components may be nonzero.
The sign condition \eqref{eq:outward-data} controls their
contribution and yields the lifespan bound \eqref{eq:lifespan}.

\textbullet\ \underline{ Kernels with a nonintegrable singularity:}
For one-dimensional fractional interactions, global regularity
with positive periodic density was studied by Do, Kiselev, Ryzhik
and Tan~\cite{DKRT} and by Shvydkoy and Tadmor~\cite{ShvydkoyTadmor}.
An and Ryzhik~\cite{AnRyzhik} proved global regularity for a class
of mildly singular kernels. For fractional interactions with
initial vacuum, Tan~\cite{TanVacuum} and Arnaiz and
Castro~\cite{ArnaizCastro} constructed solutions that develop
singularities in finite time. In our weakly singular setting,
finite-time breakdown can occur with density strictly positive
throughout $\R^n$. In several dimensions, Lear and Shvydkoy~\cite{LearShvydkoy}
developed a local theory for fractional interactions and proved
global regularity for periodic unidirectional flows when
$1<\alpha<2$. In the critical case $\alpha=1$, Lear~\cite{LearCritical}
proved global regularity under a zero initial entropy condition
or a smallness assumption on the initial data. Li, Miao, Tan, and Xue~\cite{TanXueCritical} established global
regularity for general nonvacuum data in the critical case.
Tan and Xue~\cite{TanXueSupercritical} subsequently covered
the remaining range $0<\alpha<1$.

Shvydkoy and Tadmor~\cite{ShvydkoyTadmorTopo} introduced
topological alignment kernels and proved global regularity for
the one-dimensional periodic model with nonvacuum data when
$1\leq\alpha<2$. They also treated $0<\alpha<1$ under additional
conditions on the interaction kernel or the initial data.
In several dimensions, Reynolds and Shvydkoy~\cite{ReynoldsShvydkoy}
established local well-posedness, and Lear, Reynolds and
Shvydkoy~\cite{LearReynoldsShvydkoy} proved global regularity
throughout $0<\alpha<2$ for parallel shear flocks and obtained
global solutions for nearly aligned flocks.

\section{Sobolev and alignment estimates}\label{sec:alignment}

Throughout this section, $0<\sigma<n$ and $m>n/2+1$ is an integer.
Constants denoted by $C$ may depend on $n,m,\sigma$ and the fixed
cutoff functions.
For integer orders we use the derivative norms
\[
\|f\|_{H^k}^2=\sum_{|\alpha|\le k}\|\partial^\alpha f\|_{L^2}^2,
\qquad
\|f\|_{\dot H^k}^2=\sum_{|\alpha|=k}\|\partial^\alpha f\|_{L^2}^2.
\]

\subsection{Product estimates and frequency decomposition}

Firstly, we recall the product and interpolation estimates
used below; see \cite[Chapters~1--2]{BCD}.
For an integer $k\ge1$ and
$f,g\in L^\infty\cap\dot H^k$,
\begin{equation}\label{eq:homogeneous-product-full}
\|D^k(fg)\|_{L^2}
\le C\left(
\|f\|_{L^\infty}\|D^kg\|_{L^2}
+\|g\|_{L^\infty}\|D^kf\|_{L^2}
\right).
\end{equation}
For $1\le j\le k-1$, the homogeneous
Gagliardo--Nirenberg inequality gives
\begin{equation}\label{eq:homogeneous-interpolation}
\|D^jf\|_{L^{2k/j}}
\le
C\|f\|_{L^\infty}^{1-j/k}
\|D^kf\|_{L^2}^{j/k}.
\end{equation}
These estimates do not require $f$ or $g$
to belong to $L^2$.

We also recall the Sobolev embedding
\begin{equation}\label{eq:standard-Sobolev-embedding}
\|f\|_{W^{j,\infty}}
\le C\|f\|_{H^s},
\qquad s>n/2+j,
\end{equation}
for nonnegative integers $j$.

We use a standard low and high frequency
decomposition; see \cite[Chapter~2]{BCD}.
For completeness, we give the estimates needed
in $L^\infty\cap\dot H^{m+1}$, where the velocity
need not belong to $L^2$.

\begin{lemma}[Frequency decomposition]
\label{lem:frequency-decomposition}\leanref{Joint/GeneralVector.lean\#L10}
Let $\chi\in C_c^\infty(\R^n)$ equal one
in a neighborhood of the origin, and define
the Fourier multiplier $S$ by
\[
\widehat{Su}(\xi)=\chi(\xi)\widehat u(\xi).
\]
For $u\in L^\infty\cap\dot H^{m+1}$, we have
\begin{equation}\label{eq:frequency-split-full}
\begin{aligned}
\|(1-S)u\|_{H^{m+1}}
&\le C\|u\|_{\dot H^{m+1}},\\
\|D^jSu\|_{L^\infty}
&\le C_j\|u\|_{L^\infty},
&&j\ge0,\\
\|D^jSu\|_{L^\infty}
&\le C_j\|\nabla u\|_{L^\infty},
&&j\ge1.
\end{aligned}
\end{equation}
The constants may depend on the fixed cutoff
$\chi$.
\end{lemma}

\begin{proof}
Since $\chi=1$ near the origin,
\[
(1+|\xi|^2)^{m+1}|1-\chi(\xi)|^2
\le C|\xi|^{2(m+1)}.
\]
To use Plancherel without assuming $u\in L^2$,
observe that
\[
(i\xi_j)^{m+1}\widehat u
=\widehat{\partial_j^{m+1}u}\in L^2,
\qquad j=1,\ldots,n.
\]
On each region where $\xi_j\ne0$, this identity
represents $\widehat u$ by a locally square-integrable
function. These regions cover $\R^n\setminus\{0\}$.
Moreover,
\[
|\xi|^{2(m+1)}
\le C\sum_{j=1}^n|\xi_j|^{2(m+1)}.
\]
Consequently,
\[
\begin{aligned}
&\int_{\R^n\setminus\{0\}}
(1+|\xi|^2)^{m+1}
|1-\chi(\xi)|^2|\widehat u(\xi)|^2\,d\xi\\
&\qquad\le
C\sum_{j=1}^n
\int_{\R^n\setminus\{0\}}
|\xi_j|^{2(m+1)}|\widehat u(\xi)|^2\,d\xi\\
&\qquad=
C\sum_{j=1}^n
\|\widehat{\partial_j^{m+1}u}\|_{L^2}^2
\le C\|u\|_{\dot H^{m+1}}^2,
\end{aligned}
\]
where the last step uses Plancherel for the
$L^2$ derivatives of $u$.
Since $1-\chi$ vanishes near zero, the distribution
$(1-\chi)\widehat u$ is represented by the function
estimated above. Hence $(1-S)u\in H^{m+1}$ and
\[
\|(1-S)u\|_{H^{m+1}}
\le C\|u\|_{\dot H^{m+1}}.
\]

Since $\chi\in C_c^\infty$, its inverse Fourier
transform $\kappa$ is a Schwartz function.
In particular, $\kappa$ and all its derivatives
belong to $L^1$.
For $\kappa=\mathcal{F}^{-1}\chi$, we have
\[
Su=\kappa*u,
\qquad
\partial^\alpha Su=(\partial^\alpha\kappa)*u.
\]
Young's inequality gives
\[
\|\partial^\alpha Su\|_{L^\infty}
\le
\|\partial^\alpha\kappa\|_{L^1}\|u\|_{L^\infty},
\]
which proves the second estimate.

Since $m>n/2$, \eqref{eq:standard-Sobolev-embedding}
and the first two estimates give
\[
\begin{aligned}
\|\nabla u\|_{L^\infty}
&\le
\|\nabla Su\|_{L^\infty}
+\|\nabla(1-S)u\|_{L^\infty}\\
&\le
C\|u\|_{L^\infty}
+C\|(1-S)u\|_{H^{m+1}}\\
&\le
C\left(\|u\|_{L^\infty}+\|u\|_{\dot H^{m+1}}\right).
\end{aligned}
\]
For $|\alpha|\ge1$, choose $i$ with $\alpha_i\ge1$.
Commuting one derivative with the convolution,
we obtain
\[
\partial^\alpha Su
=(\partial^{\alpha-e_i}\kappa)*\partial_i u.
\]
Another application of Young's inequality gives
\[
\|\partial^\alpha Su\|_{L^\infty}
\le
\|\partial^{\alpha-e_i}\kappa\|_{L^1}
\|\partial_i u\|_{L^\infty}
\le C_\alpha\|\nabla u\|_{L^\infty}.
\]
This proves the third estimate.
\end{proof}

Since $m>n/2+1$, combining  Sobolev embedding 
\eqref{eq:standard-Sobolev-embedding} with
Lemma~\ref{lem:frequency-decomposition} gives
\begin{equation}\label{eq:embedding-full}
\begin{aligned}
\|\rho\|_{L^\infty}+\|\nabla\rho\|_{L^\infty}
&\le C\|\rho\|_{H^m},\\
\|\nabla u\|_{L^\infty}+\|D^2u\|_{L^\infty}
&\le C\left(
\|u\|_{L^\infty}+\|u\|_{\dot H^{m+1}}
\right).
\end{aligned}
\end{equation}

\subsection{Commutator and product estimates}

\begin{lemma}\label{lem:transport-estimates}\leanref{EASD/DensityCommutatorData.lean\#L15}
Let $\rho\in H^m$ and $u\in L^\infty\cap\dot H^{m+1}$.
Then
\begin{equation}\label{eq:density-commutator-full}
\begin{aligned}
\sum_{|\alpha|\le m}
\|[\partial^\alpha,u\cdot\nabla]\rho\|_{L^2}\le C\|\nabla u\|_{L^\infty}\|\rho\|_{H^m}
+C\|\nabla\rho\|_{L^\infty}\|u\|_{\dot H^{m+1}}.
\end{aligned}
\end{equation}
Moreover,
\[
\|\rho\nabla\cdot u\|_{H^m}
\le C\left(
\|\nabla u\|_{L^\infty}\|\rho\|_{H^m}
+\|\rho\|_{L^\infty}\|u\|_{\dot H^{m+1}}\right),
\]
and
\[
\sum_{|\alpha|=m+1}\|[\partial^\alpha,u\cdot\nabla]u\|_{L^2}
\le C\|\nabla u\|_{L^\infty}\|u\|_{\dot H^{m+1}}.
\]
\end{lemma}

\begin{proof}
We first carry out the calculations for smooth functions.
We use the frequency decomposition $u=Su+(1-S)u$
from \eqref{eq:frequency-split-full}.
For $|\alpha|\le m$, we have
\[
\begin{aligned}
\relax[\partial^\alpha,u\cdot\nabla]\rho
&=[\partial^\alpha,Su\cdot\nabla]\rho
+[\partial^\alpha,(1-S)u\cdot\nabla]\rho,\\
\rho\nabla\cdot u
&=\rho\nabla\cdot Su+\rho\nabla\cdot(1-S)u.
\end{aligned}
\]

\medskip
\noindent\emph{The low-frequency commutator.}
By Leibniz's rule,
\[
[\partial^\alpha,Su\cdot\nabla]\rho
=
\sum_{0<\beta\le\alpha}
\binom{\alpha}{\beta}
(\partial^\beta Su)\cdot
\nabla\partial^{\alpha-\beta}\rho,
\]
where the term $\beta=0$ cancels in the commutator.
Since $|\beta|\ge1$, \eqref{eq:frequency-split-full}
bounds $\|\partial^\beta Su\|_{L^\infty}$
by $C\|\nabla u\|_{L^\infty}$.
Also, $|\alpha|-|\beta|+1\le m$, so H\"older's
inequality gives
\[
\begin{aligned}
\|[\partial^\alpha,Su\cdot\nabla]\rho\|_{L^2}
&\le
C\sum_{0<\beta\le\alpha}
\|\partial^\beta Su\|_{L^\infty}
\|\nabla\partial^{\alpha-\beta}\rho\|_{L^2}\\
&\le C\|\nabla u\|_{L^\infty}\|\rho\|_{H^m}.
\end{aligned}
\]
Summing over $|\alpha|\le m$, we obtain
\begin{equation}\label{eq:low-frequency-commutator}
\sum_{|\alpha|\le m}
\|[\partial^\alpha,Su\cdot\nabla]\rho\|_{L^2}
\le C\|\nabla u\|_{L^\infty}\|\rho\|_{H^m}.
\end{equation}

\medskip
\noindent\emph{The high-frequency commutator.}
Leibniz's rule gives
\[
[\partial^\alpha,(1-S)u\cdot\nabla]\rho
=
\sum_{0<\beta\le\alpha}
\binom{\alpha}{\beta}
\bigl(\partial^\beta(1-S)u\bigr)\cdot
\nabla\partial^{\alpha-\beta}\rho.
\]
Writing $k=|\alpha|$ and $j=|\beta|$, we estimate $D^j(1-S)u\,D^{k-j+1}\rho$,
where $1\le j\le k\le m$.
For $j=1$ or $j=k$, H\"older's inequality gives
\[
\begin{aligned}
\|D(1-S)u\,D^k\rho\|_{L^2}
&\le
\|\nabla(1-S)u\|_{L^\infty}\|D^k\rho\|_{L^2},\\
\|D^k(1-S)u\,D\rho\|_{L^2}
&\le
\|D^k(1-S)u\|_{L^2}\|\nabla\rho\|_{L^\infty}.
\end{aligned}
\]
For $k=1$, the first estimate suffices.

For $1<j<k$, apply
\eqref{eq:homogeneous-interpolation}
to $\nabla(1-S)u$ and $\nabla\rho$,
with total derivative order $k-1$:
\[
\begin{aligned}
\|D^j(1-S)u\|_{L^{\frac{2(k-1)}{j-1}}}
&\le
C\|\nabla(1-S)u\|_{L^\infty}^{\frac{k-j}{k-1}}
\|D^k(1-S)u\|_{L^2}^{\frac{j-1}{k-1}},\\
\|D^{k-j+1}\rho\|_{L^{\frac{2(k-1)}{k-j}}}
&\le
C\|\nabla\rho\|_{L^\infty}^{\frac{j-1}{k-1}}
\|D^k\rho\|_{L^2}^{\frac{k-j}{k-1}}.
\end{aligned}
\]
Since
\[
\frac{j-1}{2(k-1)}+\frac{k-j}{2(k-1)}=\frac12,
\]
H\"older's inequality yields
\[
\begin{aligned}
&\|D^j(1-S)u\,D^{k-j+1}\rho\|_{L^2}\\
&\quad\le
C\left(
\|\nabla(1-S)u\|_{L^\infty}\|D^k\rho\|_{L^2}
\right)^{\frac{k-j}{k-1}}
\left(
\|D^k(1-S)u\|_{L^2}\|\nabla\rho\|_{L^\infty}
\right)^{\frac{j-1}{k-1}}\\
&\quad\le
C\left(
\|\nabla(1-S)u\|_{L^\infty}\|D^k\rho\|_{L^2}
+\|D^k(1-S)u\|_{L^2}\|\nabla\rho\|_{L^\infty}
\right),
\end{aligned}
\]
where we used $a^{1-\theta}b^\theta\le a+b$
with $\theta=(j-1)/(k-1)$.

Summing these bounds over $|\alpha|\le m$,
with the zero-order commutator equal to zero, gives
\[
\begin{aligned}
&\sum_{|\alpha|\le m}
\|[\partial^\alpha,(1-S)u\cdot\nabla]\rho\|_{L^2}\\
&\quad\le
C\|\nabla(1-S)u\|_{L^\infty}\|\rho\|_{H^m}
+C\|(1-S)u\|_{H^m}\|\nabla\rho\|_{L^\infty}.
\end{aligned}
\]
Finally, \eqref{eq:frequency-split-full} gives
\[
\begin{aligned}
\|\nabla(1-S)u\|_{L^\infty}
&\le
\|\nabla u\|_{L^\infty}+\|\nabla Su\|_{L^\infty}
\le C\|\nabla u\|_{L^\infty},\\
\|(1-S)u\|_{H^m}&\leq \|(1-S)u\|_{H^{m+1}}
\le C\|u\|_{\dot H^{m+1}}.
\end{aligned}
\]
Consequently,
\begin{equation}\label{eq:high-frequency-commutator}
\begin{aligned}
\sum_{|\alpha|\le m}
\|[\partial^\alpha,(1-S)u\cdot\nabla]\rho\|_{L^2}\le
C\|\nabla u\|_{L^\infty}\|\rho\|_{H^m}
+C\|u\|_{\dot H^{m+1}}\|\nabla\rho\|_{L^\infty}.
\end{aligned}
\end{equation}

Adding \eqref{eq:low-frequency-commutator} and
\eqref{eq:high-frequency-commutator} proves
\eqref{eq:density-commutator-full}.

\medskip
\noindent\emph{The products involving the divergence.}
For the low frequencies, Leibniz's rule gives
\[
\partial^\alpha(\rho\nabla\cdot Su)
=
\sum_{\beta\le\alpha}
\binom{\alpha}{\beta}
(\partial^\beta\rho)\,
\partial^{\alpha-\beta}(\nabla\cdot Su).
\]
Since every factor involving $Su$ contains at least
one derivative, \eqref{eq:frequency-split-full} gives
$$\|\partial^{\alpha-\beta}(\nabla\cdot Su)\|_{L^\infty}
\le C\|\nabla u\|_{L^\infty}.$$
H\"older's inequality and summation over $|\alpha|\le m$
therefore yield
\[
\|\rho\nabla\cdot Su\|_{H^m}
\le C\|\rho\|_{H^m}\|\nabla u\|_{L^\infty}.
\]

For the high frequencies,
\eqref{eq:homogeneous-product-full}, applied at
each positive derivative order together with
the $L^2$ product bound, gives
\[
\begin{aligned}
\|\rho\nabla\cdot(1-S)u\|_{H^m}
\le{}&
C\|\rho\|_{L^\infty}
\|\nabla\cdot(1-S)u\|_{H^m}+C\|\rho\|_{H^m}
\|\nabla\cdot(1-S)u\|_{L^\infty}.
\end{aligned}
\]
By \eqref{eq:frequency-split-full},
\[
\begin{aligned}
\|\nabla\cdot(1-S)u\|_{H^m}
&\le C\|(1-S)u\|_{H^{m+1}}
\le C\|u\|_{\dot H^{m+1}},\\
\|\nabla\cdot(1-S)u\|_{L^\infty}
&\le C\bigl(
\|\nabla u\|_{L^\infty}+\|\nabla Su\|_{L^\infty}
\bigr)
\le C\|\nabla u\|_{L^\infty}.
\end{aligned}
\]
Combining both contributions, we obtain
\begin{equation}\label{eq:density-divergence-product}
\|\rho\nabla\cdot u\|_{H^m}
\le C\left(
\|\nabla u\|_{L^\infty}\|\rho\|_{H^m}
+\|\rho\|_{L^\infty}\|u\|_{\dot H^{m+1}}
\right).
\end{equation}

\medskip
\noindent\emph{The velocity commutator.}
For $|\alpha|=m+1$, Leibniz's rule gives
\[
[\partial^\alpha,u\cdot\nabla]u
=
\sum_{0<\beta\le\alpha}
\binom{\alpha}{\beta}
(\partial^\beta u)\cdot
\nabla\partial^{\alpha-\beta}u.
\]
Writing $j=|\beta|$, we estimate products
$D^ju\,D^{m+2-j}u$, with $1\le j\le m+1$.
For $j=1,m+1$, H\"older's inequality bounds them
in $L^2$ by
$C\|\nabla u\|_{L^\infty}\|D^{m+1}u\|_{L^2}$.

For $1<j<m+1$, applying
\eqref{eq:homogeneous-interpolation} to $\nabla u$
with total derivative order $m$ gives
\[
\begin{aligned}
\|D^ju\|_{L^{\frac{2m}{j-1}}}
&\le
C\|\nabla u\|_{L^\infty}^{\frac{m+1-j}{m}}
\|D^{m+1}u\|_{L^2}^{\frac{j-1}{m}},\\
\|D^{m+2-j}u\|_{L^{\frac{2m}{m+1-j}}}
&\le
C\|\nabla u\|_{L^\infty}^{\frac{j-1}{m}}
\|D^{m+1}u\|_{L^2}^{\frac{m+1-j}{m}}.
\end{aligned}
\]
Since
\[
\frac{j-1}{2m}+\frac{m+1-j}{2m}=\frac12,
\]
H\"older's inequality yields the same bound:
\[
\|D^ju\,D^{m+2-j}u\|_{L^2}
\le C\|\nabla u\|_{L^\infty}\|D^{m+1}u\|_{L^2}.
\]
Summing gives
\begin{equation}\label{eq:velocity-commutator}
\sum_{|\alpha|=m+1}
\|[\partial^\alpha,u\cdot\nabla]u\|_{L^2}
\le C\|\nabla u\|_{L^\infty}\|u\|_{\dot H^{m+1}}.
\end{equation}
No $L^2$ control of lower derivatives of $u$
is required.

\medskip
\noindent\emph{Extension to Sobolev functions.}
For general functions in the stated spaces, apply the
preceding estimates to the spatial mollifications
$\rho_h=\eta_h*\rho$ and $u_h=\eta_h*u$, where
$\eta_h$ is a nonnegative standard mollifier.
Convolution commutes with derivatives and does not
increase the norms appearing on the right-hand sides,
so the estimates are uniform in $h$.
As $h\to0$, we have
\[
\rho_h\to\rho \quad\text{in }H^m,
\qquad
D^{m+1}u_h\to D^{m+1}u \quad\text{in }L^2.
\]
Thus the velocity converges in the homogeneous
$\dot H^{m+1}$ seminorm; no membership in
$H^{m+1}$ is assumed.
The Sobolev embedding
\eqref{eq:standard-Sobolev-embedding} and
Lemma~\ref{lem:frequency-decomposition}
also give local uniform convergence of the functions
and their first derivatives.
Consequently, the products and commutators converge
in distributions to the corresponding expressions
for $\rho$ and $u$.
The commutators are uniformly bounded in $L^2$,
and $\rho_h\nabla\cdot u_h$ is uniformly bounded
in $H^m$. Weak compactness gives subsequential
limits in these spaces, identified by the
distributional convergence.
Weak lower semicontinuity then yields the asserted
estimates.
\end{proof}

\subsection{Estimates for the alignment operator}

Throughout this subsection
$m>n/2+1$ is an integer. The density may be signed.

\begin{lemma}
\label{lem:alignment-full}\leanref{EASD/PhysicalAlignmentHigh.lean\#L58}
Let $\rho\in H^m\cap L^1$ and
$u\in L^\infty\cap\dot H^{m+1}$.
The alignment integral is absolutely convergent and
satisfies
\begin{equation}\label{eq:A-zero-full}
\|A_\sigma[\rho,u]\|_{L^\infty}
\le C\bigl(
\|\rho\|_{L^\infty}+\|\rho\|_{L^1}
\bigr)\|u\|_{L^\infty}
\end{equation}
and
\begin{equation}\label{eq:A-high-full}
\begin{aligned}
\|A_\sigma[\rho,u]\|_{\dot H^{m+1}}
\le{}&
C\bigl(
\|\rho\|_{L^\infty}+\|\rho\|_{L^1}
\bigr)\|u\|_{\dot H^{m+1}}+C\|\nabla u\|_{L^\infty}\|\rho\|_{H^m}
+C\|\rho\|_{L^1}\|u\|_{L^\infty}.
\end{aligned}
\end{equation}
\end{lemma}

\begin{proof}
Splitting at distance one gives
\begin{equation}\label{eq:convolution-full}
\begin{aligned}
\sup_{x\in\R^n}
\int_{\R^n}\frac{|\rho(y)|}{|x-y|^\sigma}\,dy
&\le
\|\rho\|_{L^\infty}
\int_{|z|<1}\frac{dz}{|z|^\sigma}
+\|\rho\|_{L^1}\\
&=
\frac{|\mathbb S^{n-1}|}{n-\sigma}
\|\rho\|_{L^\infty}
+\|\rho\|_{L^1}.
\end{aligned}
\end{equation}
Since $|u(y)-u(x)|\le2\|u\|_{L^\infty}$,
this proves absolute convergence and
\eqref{eq:A-zero-full}.

Choose $\chi\in C_c^\infty(\R^n)$ with
$0\le\chi\le1$, equal to one on the unit ball
and zero outside the ball of radius two. Set
\[
K^{\mathrm{near}}(z)=\frac{\chi(z)}{|z|^\sigma},
\qquad
K^{\mathrm{far}}(z)=\frac{1-\chi(z)}{|z|^\sigma}.
\]
We decompose
\[
A_\sigma[\rho,u]
=A_\sigma^{\mathrm{near}}[\rho,u]
+A_\sigma^{\mathrm{far}}[\rho,u],
\]
where the two contributions correspond to
$K^{\mathrm{near}}$ and $K^{\mathrm{far}}$,
respectively. We omit $[\rho,u]$ when the
arguments are clear.

Near zero,
\[
|K^{\mathrm{near}}(z)|
+|z|\,|\nabla K^{\mathrm{near}}(z)|
\le C|z|^{-\sigma}.
\]
Both terms have compact support, and hence
\begin{equation}\label{eq:weighted-kernel-full}
\int_{\R^n}
\bigl(
|K^{\mathrm{near}}(z)|
+|z|\,|\nabla K^{\mathrm{near}}(z)|
\bigr)\,dz<\infty.
\end{equation}
This holds throughout $0<\sigma<n$, even when
$\nabla K^{\mathrm{near}}$ is not integrable.

\medskip
\noindent\emph{The contribution near the origin.}
We first establish the distributional identity
\begin{equation}\label{eq:A-gradient-formula-full}
\begin{aligned}
\partial_i A_\sigma^{\mathrm{near}}(x)
={}&
\int_{\R^n}\partial_iK^{\mathrm{near}}(z)
\bigl(u(x-z)-u(x)\bigr)\rho(x-z)\,dz\\
&-\partial_i u(x)(K^{\mathrm{near}}*\rho)(x).
\end{aligned}
\end{equation}
Indeed, $|u(x-z)-u(x)|
\le |z|\,\|\nabla u\|_{L^\infty}$,
where $\nabla u$ is bounded by
\eqref{eq:embedding-full}. Together with
\eqref{eq:weighted-kernel-full}, this proves
absolute convergence of the first integral.
The convolution term is controlled by
$\|K^{\mathrm{near}}\|_{L^1}\|\rho\|_{L^\infty}$.

To justify \eqref{eq:A-gradient-formula-full},
we truncate the kernel near zero. We will show
that the truncated alignment terms converge
uniformly to $A_\sigma^{\mathrm{near}}$ and
that their derivatives converge uniformly to
the right-hand side of
\eqref{eq:A-gradient-formula-full}.
Passing to the limit in distributions will
then prove the identity.

Choose a smooth cutoff $\theta_\varepsilon$
equal to zero on $\{|z|\le\varepsilon\}$ and
one on $\{|z|\ge2\varepsilon\}$, with
$0\le\theta_\varepsilon\le1$ and
$|\nabla\theta_\varepsilon|\le C/\varepsilon$.
Since $\theta_\varepsilon-1$ vanishes outside
$\{|z|<2\varepsilon\}$, the difference between
the truncated alignment term and
$A_\sigma^{\mathrm{near}}$ satisfies
\begin{equation}\label{eq:alignment-cutoff-zero}
\begin{aligned}
&\left\|
\int_{\R^n}(\theta_\varepsilon(z)-1)
K^{\mathrm{near}}(z)
\bigl(u(\cdot-z)-u(\cdot)\bigr)\rho(\cdot-z)\,dz
\right\|_{L^\infty}\\
&\quad\le
\|\nabla u\|_{L^\infty}\|\rho\|_{L^\infty}
\int_{|z|<2\varepsilon}|z|\,|K^{\mathrm{near}}(z)|\,dz
\le C\|\nabla u\|_{L^\infty}\|\rho\|_{L^\infty}
\varepsilon^{n+1-\sigma}.
\end{aligned}
\end{equation}
Thus the truncated alignment terms converge
uniformly.

We next prove convergence of their derivatives.
Differentiating with respect to $x_i$, while
keeping $y$ as the integration variable, gives
\[
\begin{aligned}
\partial_i\int_{\R^n}
(\theta_\varepsilon K^{\mathrm{near}})(x-y)
\bigl(u(y)-u(x)\bigr)\rho(y)\,dy&=
\int_{\R^n}\theta_\varepsilon(x-y)
\partial_iK^{\mathrm{near}}(x-y)
\bigl(u(y)-u(x)\bigr)\rho(y)\,dy\\
&\quad+
\int_{\R^n}\partial_i\theta_\varepsilon(x-y)
K^{\mathrm{near}}(x-y)
\bigl(u(y)-u(x)\bigr)\rho(y)\,dy\\
&\quad-
\partial_i u(x)\int_{\R^n}
(\theta_\varepsilon K^{\mathrm{near}})(x-y)\rho(y)\,dy.
\end{aligned}
\]
After changing variables to $z=x-y$ and
subtracting the right-hand side of
\eqref{eq:A-gradient-formula-full},
the difference is
\[
\begin{aligned}
&\int_{\R^n}(\theta_\varepsilon(z)-1)
\partial_iK^{\mathrm{near}}(z)
\bigl(u(x-z)-u(x)\bigr)\rho(x-z)\,dz\\
&\quad+
\int_{\R^n}\partial_i\theta_\varepsilon(z)
K^{\mathrm{near}}(z)
\bigl(u(x-z)-u(x)\bigr)\rho(x-z)\,dz\\
&\quad-
\partial_i u(x)\int_{\R^n}
(\theta_\varepsilon(z)-1)K^{\mathrm{near}}(z)\rho(x-z)\,dz.
\end{aligned}
\]
The first and third integrals are supported
in $\{|z|<2\varepsilon\}$, whereas the second
is supported in
$\{\varepsilon<|z|<2\varepsilon\}$.
Using
$|u(x-z)-u(x)|\le |z|\,\|\nabla u\|_{L^\infty}$,
their sum is bounded in absolute value,
uniformly in $x$, by
\begin{multline}\label{eq:alignment-cutoff-gradient}
\|\nabla u\|_{L^\infty}\|\rho\|_{L^\infty}
\Bigg(
\int_{|z|<2\varepsilon}
\bigl(|z|\,|\partial_iK^{\mathrm{near}}(z)|
+|K^{\mathrm{near}}(z)|\bigr)\,dz
+\frac C\varepsilon
\int_{\varepsilon<|z|<2\varepsilon}|z|^{1-\sigma}\,dz
\Bigg)\\
\le
C\|\nabla u\|_{L^\infty}\|\rho\|_{L^\infty}
\varepsilon^{n-\sigma}.
\end{multline}
Here we used the bounds near zero underlying
\eqref{eq:weighted-kernel-full}.

Since $\sigma<n$, both
\eqref{eq:alignment-cutoff-zero} and
\eqref{eq:alignment-cutoff-gradient} tend to zero.
The truncated alignment terms therefore converge
uniformly, together with their derivatives
in the sense described above.
Passing to the limit in distributions proves
\eqref{eq:A-gradient-formula-full}.
The argument also applies to
$\rho\in L^1\cap L^\infty$ and
$u\in W^{1,\infty}$, with derivatives understood
in the weak sense.

For the highest derivatives, we first work with
smooth functions and justify the approximation below.
The fundamental theorem of calculus gives
\[
u(x-z)-u(x)
=-\int_0^1 z\cdot\nabla u(x-\theta z)\,d\theta.
\]
Applying \eqref{eq:homogeneous-product-full}
to the translated factors, and using invariance
of the norms under translations, we obtain
\[
\begin{aligned}
\left\|
D^m\bigl(
\nabla u(\cdot-\theta z)\rho(\cdot-z)
\bigr)
\right\|_{L^2}&\le
C\left(
\|\nabla u\|_{L^\infty}\|D^m\rho\|_{L^2}
+\|\rho\|_{L^\infty}\|D^m\nabla u\|_{L^2}
\right)\\
&\le
C\left(
\|\nabla u\|_{L^\infty}\|\rho\|_{H^m}
+\|\rho\|_{L^\infty}\|u\|_{\dot H^{m+1}}
\right),
\end{aligned}
\]
uniformly in $z$ and $\theta$.
Minkowski's inequality therefore gives
\[
\begin{aligned}
&\left\|
D^m\int_{\R^n}
\partial_iK^{\mathrm{near}}(z)
\bigl(u(\cdot-z)-u(\cdot)\bigr)
\rho(\cdot-z)\,dz
\right\|_{L^2}\\
&\quad\le
\int_{\R^n}|z|\,|\partial_iK^{\mathrm{near}}(z)|
\int_0^1
\left\|
D^m\bigl(
\nabla u(\cdot-\theta z)\rho(\cdot-z)
\bigr)
\right\|_{L^2}\,d\theta\,dz\\
&\quad\le
C\left(
\|\nabla u\|_{L^\infty}\|\rho\|_{H^m}
+\|\rho\|_{L^\infty}\|u\|_{\dot H^{m+1}}
\right),
\end{aligned}
\]
where the last step uses
\eqref{eq:weighted-kernel-full}.

For the second term in
\eqref{eq:A-gradient-formula-full},
the product estimate and Young's inequality give
\[
\begin{aligned}
\|D^m(\partial_i u(K^{\mathrm{near}}*\rho))\|_{L^2}
\le{}&
C\|\nabla u\|_{L^\infty}
\|K^{\mathrm{near}}*\rho\|_{H^m}+C\|u\|_{\dot H^{m+1}}
\|K^{\mathrm{near}}*\rho\|_{L^\infty}\\
\le{}&
C\|K^{\mathrm{near}}\|_{L^1}
\left(
\|\nabla u\|_{L^\infty}\|\rho\|_{H^m}
+\|\rho\|_{L^\infty}\|u\|_{\dot H^{m+1}}
\right).
\end{aligned}
\]
Combining these bounds for $i=1,\ldots,n$ yields
\begin{equation}\label{eq:A-near-high-full}
\|A_\sigma^{\mathrm{near}}\|_{\dot H^{m+1}}
\le C\left(
\|\nabla u\|_{L^\infty}\|\rho\|_{H^m}
+\|\rho\|_{L^\infty}\|u\|_{\dot H^{m+1}}
\right).
\end{equation}

We now extend \eqref{eq:A-near-high-full}
to the stated Sobolev spaces.
Mollify $\rho$ and $u$ in space and replace
$K^{\mathrm{near}}$ by
$\theta_\varepsilon K^{\mathrm{near}}$.
The preceding calculations apply to these
approximations. To pass to the limit, we first
check that the bounds are uniform.

By the product rule,
\[
\nabla(\theta_\varepsilon K^{\mathrm{near}})
=\theta_\varepsilon\nabla K^{\mathrm{near}}
+K^{\mathrm{near}}\nabla\theta_\varepsilon.
\]
Hence \eqref{eq:weighted-kernel-full} and the
bounds on $\theta_\varepsilon$ give
\[
\begin{aligned}
&\int_{\R^n}
\left(
|\theta_\varepsilon K^{\mathrm{near}}|
+|z|\,|\nabla(\theta_\varepsilon K^{\mathrm{near}})|
\right)\,dz\\
&\quad\le
\int_{\R^n}
\left(
|K^{\mathrm{near}}|
+|z|\,|\nabla K^{\mathrm{near}}|
\right)\,dz
+\frac C\varepsilon
\int_{\varepsilon<|z|<2\varepsilon}|z|^{1-\sigma}\,dz\\
&\quad\le C+C\varepsilon^{n-\sigma}\le C,
\qquad 0<\varepsilon<1.
\end{aligned}
\]
Moreover, convolution with a nonnegative
standard mollifier does not increase any
of the norms on the right-hand side of
\eqref{eq:A-near-high-full}.
Thus the derivatives of order $m+1$ of the
approximating alignment terms are uniformly
bounded in $L^2$.

For fixed $\varepsilon$, let the mollification
parameter tend to zero. Local uniform convergence
of $\rho$ and $u$, together with the compact
support of the truncated kernel, identifies
the limit of the alignment terms in distributions.
Weak compactness in $L^2$ and weak lower
semicontinuity therefore give
\eqref{eq:A-near-high-full} for the truncated kernel,
with a constant independent of $\varepsilon$.

Finally, \eqref{eq:alignment-cutoff-zero}
gives convergence to $A_\sigma^{\mathrm{near}}$
as $\varepsilon\to0$.
Applying the same weak compactness argument
to the derivatives of order $m+1$ proves
\eqref{eq:A-near-high-full}.
No $L^2$ control of the lower derivatives
of $u$ is required.

\medskip
\noindent\emph{The contribution away from the origin.}
We write
\[
A_\sigma^{\mathrm{far}}
=K^{\mathrm{far}}*(\rho u)
-u(K^{\mathrm{far}}*\rho).
\]
Since $K^{\mathrm{far}}$ vanishes near zero,
it is smooth and bounded. Moreover,
\[
|D^{m+1}K^{\mathrm{far}}(z)|
\le C|z|^{-\sigma-m-1},
\qquad |z|\ge2.
\]
Consequently,
\[
\int_{|z|\ge2}
|D^{m+1}K^{\mathrm{far}}(z)|^2\,dz
\le C\int_2^\infty
r^{n-1-2(\sigma+m+1)}\,dr<\infty,
\]
because $\sigma+m+1>n/2$.
Together with smoothness on bounded sets, this gives
\[
\|K^{\mathrm{far}}\|_{L^\infty}
+\|D^{m+1}K^{\mathrm{far}}\|_{L^2}\le C.
\]

For the first convolution, we place all derivatives
on the kernel. Young's inequality in the form
$L^2*L^1\subset L^2$ gives
\[
\begin{aligned}
\|D^{m+1}(K^{\mathrm{far}}*(\rho u))\|_{L^2}
&=
\|(D^{m+1}K^{\mathrm{far}})*(\rho u)\|_{L^2}\\
&\le
\|D^{m+1}K^{\mathrm{far}}\|_{L^2}
\|\rho u\|_{L^1}\\
&\le C\|\rho\|_{L^1}\|u\|_{L^\infty}.
\end{aligned}
\]
Likewise, applying Young's inequality to
$K^{\mathrm{far}}*\rho$ yields
\[
\begin{aligned}
\|K^{\mathrm{far}}*\rho\|_{L^\infty}
&\le
\|K^{\mathrm{far}}\|_{L^\infty}\|\rho\|_{L^1}
\le C\|\rho\|_{L^1},\\
\|D^{m+1}(K^{\mathrm{far}}*\rho)\|_{L^2}
&\le
\|D^{m+1}K^{\mathrm{far}}\|_{L^2}\|\rho\|_{L^1}
\le C\|\rho\|_{L^1}.
\end{aligned}
\]
These distributional differentiation identities
follow by testing against smooth compactly supported
functions and applying Fubini's theorem.

Both $u$ and $K^{\mathrm{far}}*\rho$ are therefore
bounded and have derivatives of order $m+1$ in $L^2$.
The product estimate
\eqref{eq:homogeneous-product-full} gives
\[
\begin{aligned}
\|D^{m+1}(u(K^{\mathrm{far}}*\rho))\|_{L^2}
\le{}&
C\|u\|_{L^\infty}
\|D^{m+1}(K^{\mathrm{far}}*\rho)\|_{L^2}+C\|u\|_{\dot H^{m+1}}
\|K^{\mathrm{far}}*\rho\|_{L^\infty}\\
\le{}&
C\|\rho\|_{L^1}
\left(
\|u\|_{L^\infty}+\|u\|_{\dot H^{m+1}}
\right).
\end{aligned}
\]
Combining the two contributions, we obtain
\[
\|A_\sigma^{\mathrm{far}}\|_{\dot H^{m+1}}
\le C\|\rho\|_{L^1}
\left(
\|u\|_{L^\infty}+\|u\|_{\dot H^{m+1}}
\right).
\]
Together with \eqref{eq:A-near-high-full},
this proves \eqref{eq:A-high-full}.
\end{proof}

As a consequence, the alignment map is locally
Lipschitz from
\[
(H^m\cap L^1)\times
(L^\infty\cap\dot H^{m+1})
\quad\text{into}\quad
L^\infty\cap\dot H^{m+1}.
\]
Indeed, bilinearity gives
\[
A_\sigma[\rho,u]
-A_\sigma[\widetilde\rho,\widetilde u]
=
A_\sigma[\rho-\widetilde\rho,u]
+A_\sigma[\widetilde\rho,u-\widetilde u],
\]
and the assertion follows from
\eqref{eq:A-zero-full},
\eqref{eq:A-high-full}, and
\eqref{eq:embedding-full}.

\begin{lemma}
\label{lem:alignment-derivatives}\leanref{Joint/FirstUniform.lean\#L11}
Let $\rho\in L^1\cap L^\infty$ and
$u\in W^{1,\infty}$. Then
\begin{equation}\label{eq:A-first-full}
\|A_\sigma[\rho,u]\|_{W^{1,\infty}}
\le C\bigl(
\|\rho\|_{L^1}+\|\rho\|_{L^\infty}
\bigr)\|u\|_{W^{1,\infty}}.
\end{equation}
\leanref{Joint/SecondTensor.lean\#L14}If, in addition, $\rho\in W^{1,\infty}$
and $u\in W^{2,\infty}$, then
\begin{equation}\label{eq:A-second-full}
\begin{aligned}
\|D^2A_\sigma[\rho,u]\|_{L^\infty}
\le{}&
C\bigl(
\|\rho\|_{L^\infty}+\|\rho\|_{L^1}
\bigr)\|D^2u\|_{L^\infty}\\
&+C\|\nabla u\|_{L^\infty}
\|\nabla\rho\|_{L^\infty}+C\|\rho\|_{L^1}
\bigl(
\|\nabla u\|_{L^\infty}+\|u\|_{L^\infty}
\bigr).
\end{aligned}
\end{equation}
\end{lemma}

\begin{proof}
We use the decomposition into
$A_\sigma^{\mathrm{near}}$ and
$A_\sigma^{\mathrm{far}}$ introduced above.

\medskip
\noindent\emph{First derivatives.}
By \eqref{eq:A-gradient-formula-full},
the bound
$|u(x-z)-u(x)|\le|z|\,\|\nabla u\|_{L^\infty}$
gives
\[
\begin{aligned}
\|\partial_i A_\sigma^{\mathrm{near}}\|_{L^\infty}
\le{}&
\|\nabla u\|_{L^\infty}\|\rho\|_{L^\infty}
\int_{\R^n}|z|\,|\partial_iK^{\mathrm{near}}(z)|\,dz+\|\partial_i u\|_{L^\infty}
\|K^{\mathrm{near}}\|_{L^1}\|\rho\|_{L^\infty}\\
\le{}&
C\|\nabla u\|_{L^\infty}\|\rho\|_{L^\infty},
\end{aligned}
\]
where we used \eqref{eq:weighted-kernel-full}
and Young's inequality.

For the far contribution, differentiating
$K^{\mathrm{far}}*(\rho u)-u(K^{\mathrm{far}}*\rho)$
gives
\[
\begin{aligned}
\partial_i A_\sigma^{\mathrm{far}}
={}&
(\partial_iK^{\mathrm{far}})*(\rho u)
-\partial_i u(K^{\mathrm{far}}*\rho)-u((\partial_iK^{\mathrm{far}})*\rho).
\end{aligned}
\]
Since $K^{\mathrm{far}}$ and its derivatives
are bounded, Young's inequality yields
\[
\begin{aligned}
\|\partial_i A_\sigma^{\mathrm{far}}\|_{L^\infty}
&\le{}
\|\partial_iK^{\mathrm{far}}\|_{L^\infty}
\|\rho u\|_{L^1}+\|\partial_i u\|_{L^\infty}
\|K^{\mathrm{far}}\|_{L^\infty}\|\rho\|_{L^1}+\|u\|_{L^\infty}
\|\partial_iK^{\mathrm{far}}\|_{L^\infty}
\|\rho\|_{L^1}\\
&\le{}
C\|\rho\|_{L^1}
\bigl(\|\nabla u\|_{L^\infty}+\|u\|_{L^\infty}\bigr).
\end{aligned}
\]
Summing over $i$ and using
\eqref{eq:A-zero-full} proves
\eqref{eq:A-first-full}.

\medskip
\noindent\emph{Second derivatives.}
We first perform the calculation for smooth functions.
Differentiating \eqref{eq:A-gradient-formula-full}
with respect to $x_j$, while keeping $z$ fixed, gives
\[
\begin{aligned}
\partial_j\partial_i A_\sigma^{\mathrm{near}}(x)
={}&
\int_{\R^n}\partial_iK^{\mathrm{near}}(z)
\bigl(\partial_j u(x-z)-\partial_j u(x)\bigr)
\rho(x-z)\,dz\\
&+\int_{\R^n}\partial_iK^{\mathrm{near}}(z)
\bigl(u(x-z)-u(x)\bigr)
\partial_j\rho(x-z)\,dz\\
&-\partial_j\partial_i u(x)
(K^{\mathrm{near}}*\rho)(x)\\
&-\partial_i u(x)
(K^{\mathrm{near}}*\partial_j\rho)(x).
\end{aligned}
\]
The two increments satisfy
\[
\begin{aligned}
|\partial_j u(x-z)-\partial_j u(x)|
&\le |z|\,\|D^2u\|_{L^\infty},\\
|u(x-z)-u(x)|
&\le |z|\,\|\nabla u\|_{L^\infty}.
\end{aligned}
\]
Thus \eqref{eq:weighted-kernel-full} justifies
differentiation under the integral and gives,
together with Young's inequality,
\[
\begin{aligned}
\|\partial_j\partial_i
A_\sigma^{\mathrm{near}}\|_{L^\infty}
\le{}&
\left(
\int_{\R^n}|z|\,|\partial_iK^{\mathrm{near}}(z)|\,dz
+\|K^{\mathrm{near}}\|_{L^1}
\right)\times
\left(
\|\rho\|_{L^\infty}\|D^2u\|_{L^\infty}
+\|\nabla u\|_{L^\infty}
\|\nabla\rho\|_{L^\infty}
\right)\\
\le{}&
C\left(
\|\rho\|_{L^\infty}\|D^2u\|_{L^\infty}
+\|\nabla u\|_{L^\infty}
\|\nabla\rho\|_{L^\infty}
\right).
\end{aligned}
\]

For the far contribution,
\[
\begin{aligned}
\partial_j\partial_i A_\sigma^{\mathrm{far}}
={}&
(\partial_j\partial_iK^{\mathrm{far}})*(\rho u)
-\partial_j\partial_i u(K^{\mathrm{far}}*\rho)\\
&-\partial_i u((\partial_jK^{\mathrm{far}})*\rho)
-\partial_j u((\partial_iK^{\mathrm{far}})*\rho)\\
&-u((\partial_j\partial_iK^{\mathrm{far}})*\rho).
\end{aligned}
\]
Applying Young's inequality to each convolution,
as for the first derivatives, gives
\[
\begin{aligned}
\|D^2A_\sigma^{\mathrm{far}}\|_{L^\infty}
\le{}&
C\|D^2K^{\mathrm{far}}\|_{L^\infty}
\|\rho\|_{L^1}\|u\|_{L^\infty}\\
&+C\|K^{\mathrm{far}}\|_{L^\infty}
\|\rho\|_{L^1}\|D^2u\|_{L^\infty}\\
&+C\|\nabla K^{\mathrm{far}}\|_{L^\infty}
\|\rho\|_{L^1}\|\nabla u\|_{L^\infty}\\
\le{}&
C\|\rho\|_{L^1}
\left(
\|D^2u\|_{L^\infty}
+\|\nabla u\|_{L^\infty}
+\|u\|_{L^\infty}
\right).
\end{aligned}
\]
Combining the near and far estimates proves
\eqref{eq:A-second-full} for smooth functions.

For the stated regularity, apply these estimates
to spatial mollifications of $\rho$ and $u$.
The norms on the right-hand side do not increase,
so the second derivatives of the alignment terms
are uniformly bounded in $L^\infty$.
Since $\rho$ and $u$ have bounded Lipschitz
representatives, their mollifications converge
uniformly, and the densities also converge in $L^1$.
By \eqref{eq:A-zero-full} and bilinearity,
the alignment terms therefore converge uniformly.
Their second derivatives are uniformly bounded
in $L^\infty$, so weak-* compactness gives
a convergent subsequence. Distributional convergence
identifies its limit with $D^2A_\sigma[\rho,u]$,
and weak-* lower semicontinuity yields
\eqref{eq:A-second-full}.
\end{proof}

\begin{lemma}
\label{lem:alignment-pointwise}\leanref{EAS/AlignmentGradient.lean\#L42}
Let $\rho\in H^m\cap L^1$ and
$u\in L^\infty\cap\dot H^{m+1}$.
Then $A_\sigma[\rho,u]$ is continuously
differentiable, and
\begin{equation}\label{eq:alignment-gradient-full}
\begin{aligned}
\partial_i A_\sigma[\rho,u](x)
={}&
-\sigma\int_{\R^n}
\frac{(x_i-y_i)(u(y)-u(x))\rho(y)}
{|x-y|^{\sigma+2}}\,dy\\
&-\partial_i u(x)
\int_{\R^n}\frac{\rho(y)}{|x-y|^\sigma}\,dy.
\end{aligned}
\end{equation}
Both integrals are absolutely convergent
for every $x\in\R^n$.
\end{lemma}

\begin{proof}
By \eqref{eq:A-gradient-formula-full},
\[
\begin{aligned}
\partial_i A_\sigma^{\mathrm{near}}(x)
={}&
\int_{\R^n}\partial_iK^{\mathrm{near}}(x-y)
\bigl(u(y)-u(x)\bigr)\rho(y)\,dy\\
&-\partial_i u(x)(K^{\mathrm{near}}*\rho)(x).
\end{aligned}
\]
The formula for $\partial_i A_\sigma^{\mathrm{far}}$
in Lemma~\ref{lem:alignment-derivatives}
can be written in the same form:
\[
\begin{aligned}
\partial_i A_\sigma^{\mathrm{far}}(x)
={}&
\int_{\R^n}\partial_iK^{\mathrm{far}}(x-y)
\bigl(u(y)-u(x)\bigr)\rho(y)\,dy\\
&-\partial_i u(x)(K^{\mathrm{far}}*\rho)(x).
\end{aligned}
\]
Since, for $z\ne0$,
\[
K^{\mathrm{near}}(z)+K^{\mathrm{far}}(z)
=\frac1{|z|^\sigma},
\qquad
\partial_iK^{\mathrm{near}}(z)
+\partial_iK^{\mathrm{far}}(z)
=-\sigma\frac{z_i}{|z|^{\sigma+2}},
\]
adding these identities gives
\eqref{eq:alignment-gradient-full}
in distributions.

For $|x-y|<1$, the absolute value of the
first integrand, including the factor $\sigma$,
is bounded by
\[
\sigma
\frac{|x_i-y_i|\,|u(y)-u(x)|\,|\rho(y)|}
{|x-y|^{\sigma+2}}
\le
C\|\nabla u\|_{L^\infty}\|\rho\|_{L^\infty}
|x-y|^{-\sigma}.
\]
This is integrable because $\sigma<n$.
For $|x-y|\ge1$, the same integrand is bounded by
\[
C\|u\|_{L^\infty}|\rho(y)|,
\]
which is integrable since $\rho\in L^1$.
The second integral is absolutely convergent
by \eqref{eq:convolution-full}.

It remains to show that $A_\sigma[\rho,u]$ is
continuously differentiable and that
\eqref{eq:alignment-gradient-full} holds at every point.
We will approximate it by continuously differentiable
functions and prove uniform convergence of both
the functions and their first derivatives.

First, we check that $u$ has continuous first
derivatives. By Lemma~\ref{lem:frequency-decomposition},
$(1-S)u\in H^{m+1}$ and $Su$ is smooth.
Since $m>n/2+1$, Sobolev embedding therefore
gives continuous representatives of $u$ and
its first derivatives.

Next, we truncate the singularity using
$\theta_\varepsilon$ from the proof of
Lemma~\ref{lem:alignment-full}. The resulting
alignment term is
\[
(\theta_\varepsilon K^{\mathrm{near}})*(\rho u)
-u\bigl((\theta_\varepsilon K^{\mathrm{near}})*\rho\bigr)
+A_\sigma^{\mathrm{far}}.
\]
We claim that this expression is continuously
differentiable for each fixed $\varepsilon>0$.
Indeed, $\theta_\varepsilon K^{\mathrm{near}}$
is smooth and compactly supported,
$K^{\mathrm{far}}$ has bounded continuous
derivatives, and $\rho,\rho u\in L^1$.
Dominated convergence justifies differentiation
of the convolutions and continuity of their
derivatives. Since $u$ is continuously
differentiable, the claim follows.

Finally, we show that we can remove the cutoff
while preserving continuous differentiability.
By \eqref{eq:alignment-cutoff-zero}, the truncated
alignment terms converge uniformly to
$A_\sigma[\rho,u]$.
By \eqref{eq:alignment-cutoff-gradient}, their
first derivatives converge uniformly to the
right-hand side of
\eqref{eq:alignment-gradient-full}.
The uniform limit of these continuous derivatives
is continuous. Moreover, passing to the limit
in the fundamental theorem of calculus along
coordinate segments identifies this limit
with the derivative of $A_\sigma[\rho,u]$.
Thus $A_\sigma[\rho,u]$ is continuously
differentiable and
\eqref{eq:alignment-gradient-full} holds pointwise.
\end{proof}

\section{Local existence and continuation}\label{sec:local}

We prove Theorem~\ref{thm:local-full-range} using the estimates
of Section~\ref{sec:alignment}. The construction and the
uniqueness argument are carried out in the stated Sobolev spaces.

\subsection{Mass conservation and velocity maximum principle}

We derive a priori estimates for smooth solutions with
nonnegative density. We include a common viscosity
$\varepsilon\Delta$ in both equations, with $0\le\varepsilon\le1$,
so that the final estimates also apply uniformly to the
approximations used below. The case $\varepsilon=0$
corresponds to the original system.

\begin{lemma}[Mass conservation and velocity maximum principle]
\label{lem:mass-maximum}\leanref{EASD/ViscousMassMaximum.lean\#L17}
Let $(\rho,u)$ be a smooth solution on $[0,T]$
belonging to the class \eqref{eq:local-class-full},
with $\rho\ge0$, possibly with a common viscosity
$\varepsilon\Delta$ in both equations,
where $\varepsilon\ge0$.
Then
\begin{equation}\label{eq:mass-maximum-full}
\|\rho(t)\|_{L^1}=\|\mathring\rho\|_{L^1},
\qquad
\|u(t)\|_{L^\infty}\le\|\mathring u\|_{L^\infty},
\qquad 0\le t\le T.
\end{equation}
Moreover, $t\mapsto\|u(t)\|_{L^\infty}$
is nonincreasing.
\end{lemma}

\begin{proof}
We first prove conservation of mass.
Choose $\zeta\in C_c^\infty(\R^n)$ with
$0\le\zeta\le1$, equal to one on the unit ball,
and set $\zeta_R(x)=\zeta(x/R)$.
Testing the density equation and integrating in time gives
\begin{equation}\label{eq:truncated-mass}
\begin{aligned}
&\int_{\R^n}\zeta_R(x)\rho(x,t)\,dx
-\int_{\R^n}\zeta_R(x)\mathring\rho(x)\,dx\\
&\qquad=
\int_0^t\int_{\R^n}
\left(
\rho u\cdot\nabla\zeta_R
+\varepsilon\rho\Delta\zeta_R
\right)\,dx\,ds.
\end{aligned}
\end{equation}
By the chain rule,
\[
\nabla\zeta_R(x)=\frac1R\nabla\zeta(x/R),
\qquad
\Delta\zeta_R(x)=\frac1{R^2}\Delta\zeta(x/R).
\]
Consequently,
\begin{equation}\label{eq:mass-cutoff-error}
\begin{aligned}
&\left|
\int_0^t\int_{\R^n}
\left(
\rho u\cdot\nabla\zeta_R
+\varepsilon\rho\Delta\zeta_R
\right)\,dx\,ds
\right|\\
&\qquad\le
C\int_0^t\|\rho(s)\|_{L^1}
\left(
\frac{\|u(s)\|_{L^\infty}}R
+\frac{\varepsilon}{R^2}
\right)\,ds
\longrightarrow0
\qquad\text{as }R\to\infty,
\end{aligned}
\end{equation}
where $C$ depends only on $\zeta$.
The convergence follows from the uniform bounds
on $[0,T]$ in \eqref{eq:local-class-full}.

Since $\zeta_R\to1$ pointwise and
$|\zeta_R\rho(t)|\le|\rho(t)|\in L^1$,
dominated convergence applies to the left-hand
side of \eqref{eq:truncated-mass}, also at time zero.
Together with \eqref{eq:mass-cutoff-error}, this gives
\[
\int_{\R^n}\rho(x,t)\,dx
=\int_{\R^n}\mathring\rho(x)\,dx.
\]
Since both densities are nonnegative, we conclude that
$\|\rho(t)\|_{L^1}=\|\mathring\rho\|_{L^1}$.

We next prove the velocity bound.
Multiplying the velocity equation by $2u$ and using
\[
2u\cdot\Delta u=\Delta|u|^2-2|\nabla u|^2,
\]
we obtain
\begin{equation}\label{eq:velocity-square}
(\partial_t+u\cdot\nabla-\varepsilon\Delta)|u|^2
=2u\cdot A_\sigma[\rho,u]-2\varepsilon|\nabla u|^2.
\end{equation}
The algebraic identity
\[
2u(x,t)\cdot\bigl(u(y,t)-u(x,t)\bigr)
=
|u(y,t)|^2-|u(x,t)|^2-|u(y,t)-u(x,t)|^2
\]
gives
\begin{equation}\label{eq:alignment-square}
\begin{aligned}
&2u(x,t)\cdot A_\sigma[\rho,u](x,t)\\
&\quad=
\int_{\R^n}\frac{\rho(y,t)}{|x-y|^\sigma}
\left(
|u(y,t)|^2-|u(x,t)|^2-|u(y,t)-u(x,t)|^2
\right)\,dy.
\end{aligned}
\end{equation}
If $|u(\cdot,t)|^2$ attains its maximum,
this contribution is nonpositive at any maximizing
point. On $\R^n$, however, $|u(\cdot,t)|^2$
need not have a maximum.
We therefore introduce the spatial penalization
\begin{equation}\label{eq:penalized-maximum}
Q_\delta(t)
=\max_{x\in\R^n}
\bigl(|u(x,t)|^2-\delta|x|^2\bigr),
\qquad \delta>0.
\end{equation}

By \eqref{eq:local-class-full},
\begin{equation}\label{eq:velocity-compact-bound}
\sup_{0\le t\le T}\|u(t)\|_{L^\infty}<\infty.
\end{equation}
Thus $|u(x,t)|^2-\delta|x|^2\to-\infty$
as $|x|\to\infty$.
Outside a sufficiently large ball, this expression
is smaller than its value at $x=0$.
Since $u(\cdot,t)$ is continuous, the penalized function
attains its maximum on the closed ball,
and this is also its global maximum.

At any maximizing point $x_\delta$, the gradient
of the penalized function vanishes and its
Laplacian is nonpositive. Hence
\begin{equation}\label{eq:penalized-diffusion}
\nabla|u|^2(x_\delta,t)=2\delta x_\delta,
\qquad
\Delta|u|^2(x_\delta,t)\le2n\delta.
\end{equation}
Comparison with the value at $x=0$ gives
\[
|u(x_\delta,t)|^2-\delta|x_\delta|^2
\ge |u(0,t)|^2,
\]
and therefore
\begin{equation}\label{eq:penalized-location}
\delta|x_\delta|^2
\le |u(x_\delta,t)|^2-|u(0,t)|^2
\le\|u(t)\|_{L^\infty}^2.
\end{equation}
Using \eqref{eq:penalized-diffusion},
\eqref{eq:penalized-location}, and
\eqref{eq:velocity-compact-bound}, we obtain
\begin{equation}\label{eq:penalized-transport}
\begin{aligned}
\left|u(x_\delta,t)\cdot\nabla|u|^2(x_\delta,t)\right|
&\le 2\delta|x_\delta|\,\|u(t)\|_{L^\infty}\\
&\le 2\sqrt{\delta}\,\|u(t)\|_{L^\infty}^2
\le C_T\sqrt{\delta}.
\end{aligned}
\end{equation}

Dropping the nonpositive term in
\eqref{eq:alignment-square} and using
\eqref{eq:convolution-full}, we also obtain
\begin{equation}\label{eq:penalized-alignment}
\begin{aligned}
2u(x_\delta,t)\cdot A_\sigma[\rho,u](x_\delta,t)
&\le
\left(\int_{\R^n}
\frac{\rho(y,t)}{|x_\delta-y|^\sigma}\,dy\right)
\left(\|u(t)\|_{L^\infty}^2-|u(x_\delta,t)|^2\right)\\
&\le
C_T\left(\|u(t)\|_{L^\infty}^2-|u(x_\delta,t)|^2\right)\\
&\le
C_T\left(\|u(t)\|_{L^\infty}^2-Q_\delta(t)\right),
\end{aligned}
\end{equation}
where the last inequality follows from
\eqref{eq:penalized-maximum}.

We next justify differentiation of $Q_\delta$.
For every $x\in\R^n$,
\[
\begin{aligned}
|u(x,t)|^2-\delta|x|^2
&=
|u(x,s)|^2-\delta|x|^2
+|u(x,t)|^2-|u(x,s)|^2\\
&\le Q_\delta(s)
+\bigl\||u(\cdot,t)|^2-|u(\cdot,s)|^2\bigr\|_{L^\infty}.
\end{aligned}
\]
Taking the maximum over $x$ and interchanging
$s$ and $t$ gives
\[
|Q_\delta(t)-Q_\delta(s)|
\le
\bigl\||u(\cdot,t)|^2-|u(\cdot,s)|^2\bigr\|_{L^\infty}.
\]
By the velocity equation, \eqref{eq:embedding-full}, and
\eqref{eq:A-zero-full}, we have
$\sup_{0\le t\le T}\|\partial_tu(t)\|_{L^\infty}\le C_T$.
Since $\partial_t|u|^2=2u\cdot\partial_tu$ and $u$ is bounded,
the fundamental theorem of calculus yields
\[
|Q_\delta(t)-Q_\delta(s)|\le C_T|t-s|.
\]
Thus $Q_\delta$ is Lipschitz and differentiable
almost everywhere.

Let $x_h$ be a maximizing point at time $t+h$,
where $0<h<T-t$. Then
\[
Q_\delta(t+h)=|u(x_h,t+h)|^2-\delta|x_h|^2,
\qquad
Q_\delta(t)\ge|u(x_h,t)|^2-\delta|x_h|^2.
\]
Subtracting and dividing by $h>0$, we obtain
\begin{equation}\label{eq:penalized-difference-quotient}
\frac{Q_\delta(t+h)-Q_\delta(t)}h
\le
\frac{|u(x_h,t+h)|^2-|u(x_h,t)|^2}{h}
=
\frac1h\int_t^{t+h}\partial_s|u(x_h,s)|^2\,ds.
\end{equation}
For fixed $\delta$, \eqref{eq:penalized-location}
and \eqref{eq:velocity-compact-bound} keep $x_h$
in a fixed ball. Along a subsequence,
$x_h\to x_*$ as $h\downarrow0$.
Continuity of $u$ and $Q_\delta$ gives
\[
|u(x_*,t)|^2-\delta|x_*|^2
=\lim_{h\downarrow0}Q_\delta(t+h)
=Q_\delta(t).
\]
Thus $x_*$ is a maximizing point at time $t$.
Moreover, continuity of $\partial_t|u|^2$ implies
\[
\frac1h\int_t^{t+h}\partial_s|u(x_h,s)|^2\,ds
=
\int_0^1\partial_t|u|^2(x_h,t+\theta h)\,d\theta
\longrightarrow\partial_t|u|^2(x_*,t).
\]
At every differentiability time of $Q_\delta$,
passing to the limit in
\eqref{eq:penalized-difference-quotient}
and using \eqref{eq:velocity-square} therefore gives
\[
\begin{aligned}
Q_\delta'(t)
\le \partial_t|u|^2(x_*,t)
={}&-u(x_*,t)\cdot\nabla|u|^2(x_*,t)
+\varepsilon\Delta|u|^2(x_*,t)\\
&+2u(x_*,t)\cdot A_\sigma[\rho,u](x_*,t)
-2\varepsilon|\nabla u(x_*,t)|^2.
\end{aligned}
\]
Applying \eqref{eq:penalized-transport},
\eqref{eq:penalized-diffusion}, and
\eqref{eq:penalized-alignment} at $x_*$,
and dropping the last, nonpositive term, yields
\[
Q_\delta'(t)
\le C_T\sqrt{\delta}+2n\varepsilon\delta
+C_T\left(\|u(t)\|_{L^\infty}^2-Q_\delta(t)\right)
\]
for almost every $t\in(0,T)$.
Since $Q_\delta$ is Lipschitz, integration gives
\begin{equation}\label{eq:penalized-integrated}
\begin{aligned}
Q_\delta(t)
\le{}&Q_\delta(0)
+t\bigl(C_T\sqrt{\delta}+2n\varepsilon\delta\bigr)\\
&+C_T\int_0^t
\left(\|u(s)\|_{L^\infty}^2-Q_\delta(s)\right)\,ds.
\end{aligned}
\end{equation}

For every fixed $s$ and $x$,
\eqref{eq:penalized-maximum} gives
\[
|u(x,s)|^2-\delta|x|^2
\le Q_\delta(s)\le\|u(s)\|_{L^\infty}^2.
\]
Letting $\delta\downarrow0$ and then taking
the supremum over $x$, we obtain
\[
\|u(s)\|_{L^\infty}^2
\le\liminf_{\delta\downarrow0}Q_\delta(s)
\le\limsup_{\delta\downarrow0}Q_\delta(s)
\le\|u(s)\|_{L^\infty}^2.
\]
Consequently,
\begin{equation}\label{eq:penalized-limit}
Q_\delta(s)\longrightarrow\|u(s)\|_{L^\infty}^2.
\end{equation}
Also, comparison with $x=0$ gives
$Q_\delta(s)\ge|u(0,s)|^2\ge0$, so
\[
0\le\|u(s)\|_{L^\infty}^2-Q_\delta(s)
\le\sup_{0\le r\le T}\|u(r)\|_{L^\infty}^2<\infty
\]
by \eqref{eq:velocity-compact-bound}.
Dominated convergence and \eqref{eq:penalized-limit}
therefore imply
\[
\int_0^t
\left(\|u(s)\|_{L^\infty}^2-Q_\delta(s)\right)\,ds
\longrightarrow0.
\]
Passing to the limit in
\eqref{eq:penalized-integrated}, we conclude that
\[
\|u(t)\|_{L^\infty}^2
\le\|\mathring u\|_{L^\infty}^2,
\qquad 0\le t\le T.
\]
Applying the same argument on any interval
$[s,t]\subset[0,T]$ proves that
$\|u(t)\|_{L^\infty}\le\|u(s)\|_{L^\infty}$.
Thus the velocity norm is nonincreasing.
\end{proof}

For $\varepsilon=0$, let $X$ be the flow of $u$, defined by
\[
\partial_t X(a,t)=u(X(a,t),t),
\qquad X(a,0)=a.
\]
Along each trajectory, the continuity equation gives
\[
\frac{d}{dt}\rho(X(a,t),t)
=-\rho(X(a,t),t)\,(\nabla\cdot u)(X(a,t),t).
\]
Hence
\[
\rho(X(a,t),t)
=\mathring\rho(a)\exp\left(
-\int_0^t (\nabla\cdot u)(X(a,s),s)\,ds
\right).
\]
Since $X(\cdot,t)$ maps $\mathbb R^n$ onto itself,
taking the supremum over $a$ yields
\begin{equation}\label{eq:rho-infty-full}
\|\rho(t)\|_{L^\infty}
\le \|\mathring\rho\|_{L^\infty}
\exp\left(
C\int_0^t \|\nabla u(s)\|_{L^\infty}\,ds
\right).
\end{equation}

Taking the gradient of the continuity equation gives
\[
(\partial_t+u\cdot\nabla)\nabla\rho
=-(\nabla u)^{\mathsf T}\nabla\rho
-(\nabla\cdot u)\nabla\rho
-\rho\,\nabla(\nabla\cdot u).
\]
Integrating this identity along $X$ and taking the supremum
over $a$, we obtain
\begin{equation}\label{eq:rho-gradient-infty-full}
\begin{aligned}
\|\nabla\rho(t)\|_{L^\infty}
\le{}& \|\nabla\mathring\rho\|_{L^\infty}
+C\int_0^t
\|\nabla u(s)\|_{L^\infty}
\|\nabla\rho(s)\|_{L^\infty}\,ds\\
&+C\int_0^t
\|\rho(s)\|_{L^\infty}
\|D^2u(s)\|_{L^\infty}\,ds.
\end{aligned}
\end{equation}

\subsection{Derivative estimates}

We estimate the Sobolev norms of the density and velocity,
and then the $L^1$ norm of the density gradient.
The resulting bounds will give a common a priori time interval.

\begin{lemma}[Sobolev estimate for the density]
\label{lem:density-Sobolev}\leanref{EASD/PhysicalDensityEnergy.lean\#L18}
Under the assumptions of Lemma~\ref{lem:mass-maximum},
the density satisfies
\begin{equation}\label{eq:rho-energy-full}
\begin{aligned}
\frac{d}{dt}\|\rho\|_{H^m}
\le{}&
C\|\nabla u\|_{L^\infty}\|\rho\|_{H^m}+
C\bigl(
\|\nabla\rho\|_{L^\infty}+\|\rho\|_{L^\infty}
\bigr)\|u\|_{\dot H^{m+1}},
\end{aligned}
\end{equation}
in the integrated sense, with $C$ independent
of the viscosity $\varepsilon$.
\end{lemma}

\begin{proof}
For a multi-index $\alpha$ with $|\alpha|\le m$,
differentiating the density equation gives
\begin{equation}\label{eq:rho-differentiated-full}
(\partial_t+u\cdot\nabla-\varepsilon\Delta)
\partial^\alpha\rho
=
-[\partial^\alpha,u\cdot\nabla]\rho
-\partial^\alpha(\rho\nabla\cdot u),
\end{equation}
where
\[
[\partial^\alpha,u\cdot\nabla]\rho
=
\partial^\alpha(u\cdot\nabla\rho)
-u\cdot\nabla\partial^\alpha\rho.
\]
Using $u=Su+(1-S)u$ from
\eqref{eq:frequency-split-full}, we decompose
the right-hand side as
\begin{equation}\label{eq:rho-frequency-decomposition}
\begin{aligned}
(\partial_t+u\cdot\nabla-\varepsilon\Delta)
\partial^\alpha\rho&=
-[\partial^\alpha,Su\cdot\nabla]\rho
-[\partial^\alpha,(1-S)u\cdot\nabla]\rho\\
&\qquad
-\partial^\alpha(\rho\nabla\cdot Su)
-\partial^\alpha(\rho\nabla\cdot(1-S)u).
\end{aligned}
\end{equation}
The four terms on the right-hand side are controlled by
Lemma~\ref{lem:transport-estimates}. We use its estimates
in the energy computation below.

\medskip
\noindent\emph{The energy estimate.}
We use the standard derivative norm
\[
\|\rho\|_{H^m}^2
=\sum_{|\alpha|\le m}\|\partial^\alpha\rho\|_{L^2}^2.
\]
Multiplying \eqref{eq:rho-differentiated-full}
by $\partial^\alpha\rho$ and integrating gives
\[
\begin{aligned}
\frac12\frac{d}{dt}\|\partial^\alpha\rho\|_{L^2}^2
+\varepsilon\|\nabla\partial^\alpha\rho\|_{L^2}^2
={}&
\frac12\int_{\R^n}
(\nabla\cdot u)|\partial^\alpha\rho|^2\,dx\\
&-\int_{\R^n}
[\partial^\alpha,u\cdot\nabla]\rho\,
\partial^\alpha\rho\,dx\\
&-\int_{\R^n}
\partial^\alpha(\rho\nabla\cdot u)\,
\partial^\alpha\rho\,dx.
\end{aligned}
\]
Here the transport term was integrated by parts:
\[
-\int_{\R^n}
(u\cdot\nabla\partial^\alpha\rho)
\partial^\alpha\rho\,dx
=
\frac12\int_{\R^n}
(\nabla\cdot u)|\partial^\alpha\rho|^2\,dx.
\]
These integrations can first be performed with
spatial cutoffs. The transport boundary terms
vanish because $u$ is bounded and
$|\partial^\alpha\rho|^2$ is integrable.
The diffusion identity can likewise be justified
by cutoffs and regularization.

We estimate the three terms on the right-hand side
of the energy identity. For the transport term,
\[
\frac12\sum_{|\alpha|\le m}
\left|
\int_{\R^n}(\nabla\cdot u)|\partial^\alpha\rho|^2\,dx
\right|
\le C\|\nabla u\|_{L^\infty}\|\rho\|_{H^m}^2.
\]
For the commutator, Cauchy--Schwarz and
\eqref{eq:low-frequency-commutator}--\eqref{eq:high-frequency-commutator}
give
\[
\begin{aligned}
&\sum_{|\alpha|\le m}
\left|
\int_{\R^n}[\partial^\alpha,u\cdot\nabla]\rho\,
\partial^\alpha\rho\,dx
\right|\\
&\quad\le
\|\rho\|_{H^m}
\sum_{|\alpha|\le m}
\|[\partial^\alpha,u\cdot\nabla]\rho\|_{L^2}\\
&\quad\le
C\|\nabla u\|_{L^\infty}\|\rho\|_{H^m}^2
+C\|\nabla\rho\|_{L^\infty}
\|u\|_{\dot H^{m+1}}\|\rho\|_{H^m}.
\end{aligned}
\]
For the remaining product, Cauchy--Schwarz in space
and in the sum over $\alpha$, followed by
\eqref{eq:density-divergence-product}, yields
\[
\begin{aligned}
&\sum_{|\alpha|\le m}
\left|
\int_{\R^n}\partial^\alpha(\rho\nabla\cdot u)\,
\partial^\alpha\rho\,dx
\right|\\
&\quad\le
\|\rho\nabla\cdot u\|_{H^m}\|\rho\|_{H^m}\\
&\quad\le
C\|\nabla u\|_{L^\infty}\|\rho\|_{H^m}^2
+C\|\rho\|_{L^\infty}
\|u\|_{\dot H^{m+1}}\|\rho\|_{H^m}.
\end{aligned}
\]
Summing the energy identities over $|\alpha|\le m$
and combining these bounds, we obtain
\[
\begin{aligned}
\frac12\frac{d}{dt}\|\rho\|_{H^m}^2
+\varepsilon\sum_{|\alpha|\le m}
\|\nabla\partial^\alpha\rho\|_{L^2}^2
\le{}&
C\|\nabla u\|_{L^\infty}\|\rho\|_{H^m}^2\\
&+
C\bigl(
\|\nabla\rho\|_{L^\infty}+\|\rho\|_{L^\infty}
\bigr)\|u\|_{\dot H^{m+1}}\|\rho\|_{H^m}.
\end{aligned}
\]
Dropping the nonnegative diffusion term on the
left-hand side gives the squared energy estimate.

To obtain an inequality for the norm without
dividing by a possibly vanishing quantity,
let $\delta>0$. The preceding estimate implies 
\[
\begin{aligned}
\frac{d}{dt}
\bigl(\|\rho\|_{H^m}^2+\delta^2\bigr)^{1/2}
\le{}&
C\|\nabla u\|_{L^\infty}\|\rho\|_{H^m}+
C\bigl(
\|\nabla\rho\|_{L^\infty}+\|\rho\|_{L^\infty}
\bigr)\|u\|_{\dot H^{m+1}},
\end{aligned}
\]
since
\[
\frac{\|\rho\|_{H^m}}
{\bigl(\|\rho\|_{H^m}^2+\delta^2\bigr)^{1/2}}
\le1.
\]
Integrating in time and letting $\delta\downarrow0$
proves \eqref{eq:rho-energy-full}. All constants are independent of
$\varepsilon$.
\end{proof}

\begin{lemma}[Sobolev estimate for the velocity]
\label{lem:velocity-Sobolev}\leanref{EASD/VelocityManuscript.lean\#L14}
Under the assumptions of Lemma~\ref{lem:mass-maximum},
the velocity satisfies
\begin{equation}\label{eq:u-energy-full}
\begin{aligned}
\frac{d}{dt}\|u\|_{\dot H^{m+1}}
\le{}&
C\bigl(
\|\nabla u\|_{L^\infty}
+\|\rho\|_{L^\infty}
+\|\rho\|_{L^1}
\bigr)\|u\|_{\dot H^{m+1}}\\
&+
C\|\nabla u\|_{L^\infty}\|\rho\|_{H^m}
+C\|\rho\|_{L^1}\|u\|_{L^\infty},
\end{aligned}
\end{equation}
in the integrated sense, with $C$ independent
of the viscosity $\varepsilon$.
\end{lemma}

\begin{proof}
For $|\alpha|=m+1$, differentiating the velocity
equation gives
\begin{equation}\label{eq:u-differentiated-full}
(\partial_t+u\cdot\nabla-\varepsilon\Delta)
\partial^\alpha u
=
\partial^\alpha A_\sigma[\rho,u]
-[\partial^\alpha,u\cdot\nabla]u.
\end{equation}
The commutator estimate \eqref{eq:velocity-commutator}
was proved in Lemma~\ref{lem:transport-estimates}.
We now use it in the energy identity.

Multiplying \eqref{eq:u-differentiated-full}
by $\partial^\alpha u$, taking the scalar product,
and integrating gives
\[
\begin{aligned}
\frac12\frac{d}{dt}\|\partial^\alpha u\|_{L^2}^2
+\varepsilon\|\nabla\partial^\alpha u\|_{L^2}^2
={}&
\frac12\int_{\R^n}
(\nabla\cdot u)|\partial^\alpha u|^2\,dx\\
&+\int_{\R^n}
\partial^\alpha A_\sigma[\rho,u]\cdot
\partial^\alpha u\,dx\\
&-\int_{\R^n}
[\partial^\alpha,u\cdot\nabla]u\cdot
\partial^\alpha u\,dx.
\end{aligned}
\]
As in the density estimate, integrations by
parts are justified by spatial cutoffs and,
where needed, regularization.

Using the derivative norm
\[
\|u\|_{\dot H^{m+1}}^2
=\sum_{|\alpha|=m+1}\|\partial^\alpha u\|_{L^2}^2,
\]
we sum over $|\alpha|=m+1$.
The transport term is bounded by
$C\|\nabla u\|_{L^\infty}\|u\|_{\dot H^{m+1}}^2$.
Cauchy--Schwarz bounds the alignment term by
\[
\|A_\sigma[\rho,u]\|_{\dot H^{m+1}}
\|u\|_{\dot H^{m+1}},
\]
while \eqref{eq:velocity-commutator} gives the
same bound as the transport term for the
commutator contribution.
Dropping the nonnegative diffusion term, we obtain
\[
\begin{aligned}
\frac12\frac{d}{dt}\|u\|_{\dot H^{m+1}}^2
\le{}&
C\|\nabla u\|_{L^\infty}\|u\|_{\dot H^{m+1}}^2\\
&+
\|A_\sigma[\rho,u]\|_{\dot H^{m+1}}
\|u\|_{\dot H^{m+1}}.
\end{aligned}
\]

Applying this inequality to
$(\|u\|_{\dot H^{m+1}}^2+\delta^2)^{1/2}$,
integrating in time, and letting $\delta\downarrow0$,
as in Lemma~\ref{lem:density-Sobolev}, gives
\[
\frac{d}{dt}\|u\|_{\dot H^{m+1}}
\le
C\|\nabla u\|_{L^\infty}\|u\|_{\dot H^{m+1}}
+\|A_\sigma[\rho,u]\|_{\dot H^{m+1}}
\]
in the integrated sense.
Finally, substituting \eqref{eq:A-high-full}
proves \eqref{eq:u-energy-full}.
All constants are independent of $\varepsilon$.
\end{proof}

\begin{lemma}
\label{lem:density-gradient-L1}\leanref{EASD/PhysicalDensityW11.lean\#L16}
Under the assumptions of Lemma~\ref{lem:mass-maximum},
the density satisfies
\begin{equation}\label{eq:rho-W11-full}
\frac{d}{dt}\|\nabla\rho\|_{L^1}
\le
C\|\nabla u\|_{L^\infty}\|\nabla\rho\|_{L^1}
+C\|\rho\|_{L^1}\|D^2u\|_{L^\infty},
\end{equation}
in the integrated sense, with $C$ independent
of the viscosity $\varepsilon$.
\end{lemma}

\begin{proof}
We will prove the estimate using the convex regularization
\[
\Phi_\delta(z)=\sqrt{|z|^2+\delta^2}-\delta,
\qquad \delta>0.
\]
Our first goal is to establish
\begin{equation}\label{eq:regularized-density-gradient-integrated}
\begin{aligned}
\int_{\R^n}\Phi_\delta(\nabla\rho(x,t))\,dx
\le{}&
\int_{\R^n}\Phi_\delta(\nabla\mathring\rho(x))\,dx\\
&+C\int_0^t\|\nabla u(s)\|_{L^\infty}
\int_{\R^n}\Phi_\delta(\nabla\rho(x,s))\,dx\,ds\\
&+C\int_0^t
\|\rho(s)\|_{L^1}\|D^2u(s)\|_{L^\infty}\,ds,
\end{aligned}
\end{equation}
with $C$ independent of $\delta$ and $\varepsilon$.
We first explain why this implies \eqref{eq:rho-W11-full}, and then prove
\eqref{eq:regularized-density-gradient-integrated}.

\medskip
\noindent\emph{Recovering the estimate for the density.}
The regularization satisfies
\[
0\le\Phi_\delta(z)\le|z|,
\qquad
\Phi_\delta(z)\longrightarrow|z|
\quad\text{as }\delta\downarrow0.
\]
Since $\nabla\rho(t)\in L^1$, dominated convergence gives
\[
\int_{\R^n}\Phi_\delta(\nabla\rho(x,t))\,dx
\longrightarrow\|\nabla\rho(t)\|_{L^1}.
\]
The same argument applies to the initial data.
For the time integral, we use
\[
\|\nabla u(s)\|_{L^\infty}
\int_{\R^n}\Phi_\delta(\nabla\rho(x,s))\,dx
\le
\|\nabla u(s)\|_{L^\infty}\|\nabla\rho(s)\|_{L^1}.
\]
Since $\rho\in C([0,T];W^{1,1})$ and
$\nabla u\in L^\infty(0,T;L^\infty)$
by \eqref{eq:embedding-full}, the right-hand
side is integrable in time. Thus dominated
convergence in \eqref{eq:regularized-density-gradient-integrated}
yields
\[
\begin{aligned}
\|\nabla\rho(t)\|_{L^1}
\le{}&
\|\nabla\mathring\rho\|_{L^1}\\
&+C\int_0^t
\left(
\|\nabla u(s)\|_{L^\infty}\|\nabla\rho(s)\|_{L^1}
+\|\rho(s)\|_{L^1}\|D^2u(s)\|_{L^\infty}
\right)\,ds.
\end{aligned}
\]
The argument applies starting at any time,
so this proves \eqref{eq:rho-W11-full}
in the integrated sense.

\medskip
\noindent\emph{The estimate for the regularized gradient.}
We prove
\eqref{eq:regularized-density-gradient-integrated}.
Differentiating the density equation gives
\begin{equation}\label{eq:rho-gradient-full}
\begin{aligned}
(\partial_t+u\cdot\nabla-\varepsilon\Delta)\nabla\rho
={}&-(\nabla u)^{\mathsf T}\nabla\rho
-(\nabla\cdot u)\nabla\rho-\rho\nabla(\nabla\cdot u).
\end{aligned}
\end{equation}

We first check how convexity controls the diffusion
term. Here $D\Phi_\delta$ and $D^2\Phi_\delta$
denote derivatives with respect to $z$.
Direct differentiation gives
\[
\partial_{z_i}\Phi_\delta(z)
=\frac{z_i}{\sqrt{|z|^2+\delta^2}},
\qquad
\partial_{z_j}\partial_{z_i}\Phi_\delta(z)
=\frac{\delta_{ij}}{\sqrt{|z|^2+\delta^2}}
-\frac{z_i z_j}{(|z|^2+\delta^2)^{3/2}},
\]
where $\delta_{ij}$ is the Kronecker delta.
In particular,
\[
D\Phi_\delta(z)=\frac{z}{\sqrt{|z|^2+\delta^2}}.
\]
For $h\in\R^n$, we write 
\[
D^2\Phi_\delta(z)[h,h]
=\sum_{i,j=1}^n
\partial_{z_i}\partial_{z_j}\Phi_\delta(z)\,h_i h_j.
\]
Thus Cauchy--Schwarz gives
\[
\begin{aligned}
D^2\Phi_\delta(z)[h,h]
&=\frac{|h|^2}{\sqrt{|z|^2+\delta^2}}
-\frac{(z\cdot h)^2}{(|z|^2+\delta^2)^{3/2}}\\
&\ge\frac{\delta^2|h|^2}{(|z|^2+\delta^2)^{3/2}}
\ge0.
\end{aligned}
\]
Thus $\Phi_\delta$ is convex. The chain rule gives
\[
\begin{aligned}
&(\partial_t+u\cdot\nabla-\varepsilon\Delta)
\Phi_\delta(\nabla\rho)\\
&\quad=
D\Phi_\delta(\nabla\rho)\cdot
(\partial_t+u\cdot\nabla-\varepsilon\Delta)\nabla\rho
-\varepsilon\sum_{\ell=1}^n
D^2\Phi_\delta(\nabla\rho)
[\partial_\ell\nabla\rho,\partial_\ell\nabla\rho]\\
&\quad\le
\frac{\nabla\rho}{\sqrt{|\nabla\rho|^2+\delta^2}}
\cdot
(\partial_t+u\cdot\nabla-\varepsilon\Delta)\nabla\rho.
\end{aligned}
\]
The last inequality follows from convexity
and $\varepsilon\ge0$.

We next write the inequality in divergence form
and estimate its right-hand side.
Substituting \eqref{eq:rho-gradient-full} and using
\[
\nabla\cdot\bigl(u\Phi_\delta(\nabla\rho)\bigr)
=u\cdot\nabla\Phi_\delta(\nabla\rho)
+(\nabla\cdot u)\Phi_\delta(\nabla\rho),
\]
we obtain
\[
\begin{aligned}
\partial_t\Phi_\delta(\nabla\rho)
+\nabla\cdot\bigl(u\Phi_\delta(\nabla\rho)\bigr)
-\varepsilon\Delta\Phi_\delta(\nabla\rho)
&\quad\le
-\frac{\nabla\rho}{\sqrt{|\nabla\rho|^2+\delta^2}}
\cdot(\nabla u)^{\mathsf T}\nabla\rho\\
&\qquad+
(\nabla\cdot u)\left(
\Phi_\delta(\nabla\rho)
-\frac{|\nabla\rho|^2}{\sqrt{|\nabla\rho|^2+\delta^2}}
\right)\\
&\qquad-
\rho\frac{\nabla\rho}{\sqrt{|\nabla\rho|^2+\delta^2}}
\cdot\nabla(\nabla\cdot u).
\end{aligned}
\]

To estimate the first two terms, observe that
\[
\begin{aligned}
\frac{|z|^2}{\sqrt{|z|^2+\delta^2}}
&=\Phi_\delta(z)
\left(1+\frac{\delta}{\sqrt{|z|^2+\delta^2}}\right)
\le2\Phi_\delta(z),\\
\Phi_\delta(z)-\frac{|z|^2}{\sqrt{|z|^2+\delta^2}}
&=-\frac{\delta\,\Phi_\delta(z)}
{\sqrt{|z|^2+\delta^2}}.
\end{aligned}
\]
Consequently, the first term satisfies
\[
-\frac{\nabla\rho}{\sqrt{|\nabla\rho|^2+\delta^2}}
\cdot(\nabla u)^{\mathsf T}\nabla\rho
\le
C|\nabla u|\,
\frac{|\nabla\rho|^2}{\sqrt{|\nabla\rho|^2+\delta^2}}
\le C|\nabla u|\,\Phi_\delta(\nabla\rho).
\]
For the second term, using
$\delta/\sqrt{|\nabla\rho|^2+\delta^2}\le1$,
we obtain
\[
\begin{aligned}
&(\nabla\cdot u)\left(
\Phi_\delta(\nabla\rho)
-\frac{|\nabla\rho|^2}{\sqrt{|\nabla\rho|^2+\delta^2}}
\right)\\
&\qquad=
-(\nabla\cdot u)
\frac{\delta\,\Phi_\delta(\nabla\rho)}
{\sqrt{|\nabla\rho|^2+\delta^2}}
\le C|\nabla u|\,\Phi_\delta(\nabla\rho).
\end{aligned}
\]
Finally, since $\rho\ge0$ and $|D\Phi_\delta|\le1$,
the last term satisfies
\[
-\rho\frac{\nabla\rho}{\sqrt{|\nabla\rho|^2+\delta^2}}
\cdot\nabla(\nabla\cdot u)
\le C\rho\,|D^2u|.
\]
Combining these bounds gives
\begin{equation}\label{eq:regularized-density-gradient}
\partial_t\Phi_\delta(\nabla\rho)
+\nabla\cdot\bigl(u\Phi_\delta(\nabla\rho)\bigr)
-\varepsilon\Delta\Phi_\delta(\nabla\rho)
\le C|\nabla u|\,\Phi_\delta(\nabla\rho)
+C\rho\,|D^2u|.
\end{equation}

To obtain \eqref{eq:regularized-density-gradient-integrated},
multiply \eqref{eq:regularized-density-gradient}
by the nonnegative cutoff $\zeta_R$ from
Lemma~\ref{lem:mass-maximum}.
Integrating in space and time, and moving the
spatial derivatives onto $\zeta_R$, gives
\[
\begin{aligned}
\int_{\R^n}\zeta_R\Phi_\delta(\nabla\rho(t))\,dx
\le{}&
\int_{\R^n}\zeta_R\Phi_\delta(\nabla\mathring\rho)\,dx\\
&+C\int_0^t\|\nabla u(s)\|_{L^\infty}
\int_{\R^n}\zeta_R\Phi_\delta(\nabla\rho(s))\,dx\,ds\\
&+C\int_0^t\|\rho(s)\|_{L^1}\|D^2u(s)\|_{L^\infty}\,ds\\
&+\int_0^t\int_{\R^n}\Phi_\delta(\nabla\rho)
\bigl(u\cdot\nabla\zeta_R+\varepsilon\Delta\zeta_R\bigr)\,dx\,ds.
\end{aligned}
\]
Here the diffusion term is integrated by parts twice.
Since
$\|\nabla\zeta_R\|_{L^\infty}\le C/R$,
$\|\Delta\zeta_R\|_{L^\infty}\le C/R^2$,
and $0\le\Phi_\delta(\nabla\rho)\le|\nabla\rho|$,
the absolute value of the last integral is bounded by
\[
C\int_0^t
\left(\frac{\|u(s)\|_{L^\infty}}R
+\frac{\varepsilon}{R^2}\right)
\|\nabla\rho(s)\|_{L^1}\,ds
\longrightarrow0
\qquad\text{as }R\to\infty.
\]
The convergence follows from the assumed
$L^\infty$ bound on $u$ and $W^{1,1}$ bound on $\rho$.
For the remaining cutoff terms, dominated convergence
applies because $\zeta_R\to1$, $0\le\zeta_R\le1$,
and
\[
\Phi_\delta(\nabla\rho)\le|\nabla\rho|,
\qquad
\|\nabla u(s)\|_{L^\infty}\Phi_\delta(\nabla\rho)
\le\|\nabla u(s)\|_{L^\infty}|\nabla\rho|.
\]
These bounds are integrable in space and in space-time,
respectively, by the assumed solution class and
\eqref{eq:embedding-full}.
Letting $R\to\infty$ therefore proves
\eqref{eq:regularized-density-gradient-integrated}.
\end{proof}

\begin{corollary}
\label{cor:common-apriori-bound}\leanref{EASD/CommonTime.lean\#L37}
Under the assumptions of Lemma~\ref{lem:mass-maximum},
there is a constant $C>0$, depending only on $n,m,\sigma$
and the fixed cutoffs, with the following property.
For
\begin{equation}\label{eq:common-apriori-time}
T=
\frac{1}{
2C\left(
1+\|\mathring\rho\|_{H^m}
+\|\mathring\rho\|_{W^{1,1}}
+\|\mathring u\|_{L^\infty}
+\|\mathring u\|_{\dot H^{m+1}}
\right)},
\end{equation}
we have
\begin{equation}\label{eq:common-apriori-bound}
\begin{aligned}
&1+\|\rho(t)\|_{H^m}+\|\rho(t)\|_{W^{1,1}}
+\|u(t)\|_{L^\infty}+\|u(t)\|_{\dot H^{m+1}}\\
&\quad\le
2\left(
1+\|\mathring\rho\|_{H^m}
+\|\mathring\rho\|_{W^{1,1}}
+\|\mathring u\|_{L^\infty}
+\|\mathring u\|_{\dot H^{m+1}}
\right)
\end{aligned}
\end{equation}
for every $t\le T$ in the smooth lifespan.
Both the time and the bound are independent of $0\le\varepsilon\le1$.
\end{corollary}

\begin{proof}
We combine Lemmas~\ref{lem:mass-maximum},
\ref{lem:density-Sobolev},
\ref{lem:velocity-Sobolev}, and
\ref{lem:density-gradient-L1}.
By \eqref{eq:embedding-full},
\[
\begin{aligned}
\|\rho\|_{L^\infty}+\|\nabla\rho\|_{L^\infty}
&\le C\|\rho\|_{H^m},\\
\|\nabla u\|_{L^\infty}+\|D^2u\|_{L^\infty}
&\le C\left(
\|u\|_{L^\infty}+\|u\|_{\dot H^{m+1}}
\right).
\end{aligned}
\]
We use these bounds to sum
\eqref{eq:rho-energy-full},
\eqref{eq:u-energy-full}, and
\eqref{eq:rho-W11-full}.
Each term on their right-hand sides is a product
of two norms controlled by the sum below.
Consequently,
\[
\begin{aligned}
&\frac{d}{dt}\left(
\|\rho\|_{H^m}+\|u\|_{\dot H^{m+1}}
+\|\nabla\rho\|_{L^1}
\right)\\
&\qquad\le
C\left(
1+\|\rho\|_{H^m}+\|\rho\|_{W^{1,1}}
+\|u\|_{L^\infty}+\|u\|_{\dot H^{m+1}}
\right)^2.
\end{aligned}
\]
This inequality is understood in the integrated sense.

Since $\|\rho(t)\|_{L^1}$ is constant and
$\|u(t)\|_{L^\infty}$ is nonincreasing by
Lemma~\ref{lem:mass-maximum}, integration in time
and the identity
$\|\rho\|_{W^{1,1}}=\|\rho\|_{L^1}+\|\nabla\rho\|_{L^1}$
give
\begin{equation}\label{eq:combined-norm-estimate}
\begin{aligned}
&1+\|\rho(t)\|_{H^m}+\|\rho(t)\|_{W^{1,1}}
+\|u(t)\|_{L^\infty}+\|u(t)\|_{\dot H^{m+1}}\\
&\quad\le
1+\|\mathring\rho\|_{H^m}
+\|\mathring\rho\|_{W^{1,1}}
+\|\mathring u\|_{L^\infty}
+\|\mathring u\|_{\dot H^{m+1}}\\
&\qquad+
C\int_0^t
\left(
1+\|\rho(s)\|_{H^m}+\|\rho(s)\|_{W^{1,1}}
+\|u(s)\|_{L^\infty}+\|u(s)\|_{\dot H^{m+1}}
\right)^2\,ds.
\end{aligned}
\end{equation}
Here $C$ depends only on $n,m,\sigma$ and the
fixed cutoff functions, and is independent
of $\varepsilon$.

Compare \eqref{eq:combined-norm-estimate} with $z'=Cz^2$, taking
\[
z(0)=1+\|\mathring\rho\|_{H^m}
+\|\mathring\rho\|_{W^{1,1}}
+\|\mathring u\|_{L^\infty}
+\|\mathring u\|_{\dot H^{m+1}}.
\]
Its solution is $z(t)=z(0)/(1-Cz(0)t)$.
For $t\le T$ with $T$ as in \eqref{eq:common-apriori-time},
we have $Cz(0)t\le1/2$, and hence $z(t)\le2z(0)$.
The scalar comparison proves \eqref{eq:common-apriori-bound}
for every such time in the smooth lifespan.
\end{proof}

\subsection{Construction and uniqueness}

\begin{proof}[Proof of the local existence assertion in
Theorem~\ref{thm:local-full-range}]
We first construct a local solution for each fixed viscosity
$\varepsilon>0$. Corollary~\ref{cor:common-apriori-bound}
then allows us to extend these solutions to a common time
interval on which we can pass to the limit as $\varepsilon\to0$.
We conclude by proving strong continuity in time and uniqueness.

\medskip
\noindent\emph{Viscous approximations.}
Let $\eta_\varepsilon$ be a standard nonnegative mollifier
and set
\[
\mathring\rho_\varepsilon
=\eta_\varepsilon*\mathring\rho,
\qquad
\mathring u_\varepsilon
=\eta_\varepsilon*\mathring u.
\]
For $0<\varepsilon\leq1$, we consider the system
\begin{equation}\label{eq:viscous-full}
\begin{cases}
\partial_t\rho_\varepsilon
+\nabla\cdot(\rho_\varepsilon u_\varepsilon)
=\varepsilon\Delta\rho_\varepsilon,\\
\partial_tu_\varepsilon
+u_\varepsilon\cdot\nabla u_\varepsilon
=A_\sigma[\rho_\varepsilon,u_\varepsilon]
+\varepsilon\Delta u_\varepsilon,
\end{cases}
\end{equation}
with initial data
$(\mathring\rho_\varepsilon,\mathring u_\varepsilon)$.
Since $\mathring\rho\geq0$, we have
$\mathring\rho_\varepsilon\geq0$. Moreover,
\[
\mathring\rho_\varepsilon\to\mathring\rho
\quad\text{in } H^m\cap W^{1,1},
\qquad
\mathring u_\varepsilon\to\mathring u
\quad\text{in } L^\infty\cap\dot H^{m+1}.
\]
The convergence in $L^\infty$ follows from the uniform
continuity of $\mathring u$, and convergence in
$\dot H^{m+1}$ follows by mollifying its derivatives
of order $m+1$ in $L^2$.

For fixed $\varepsilon>0$, the integral formulation is
\[
\begin{aligned}
\rho_\varepsilon(t)
={}&e^{\varepsilon t\Delta}\mathring\rho_\varepsilon
-\int_0^t
\nabla\cdot e^{\varepsilon(t-s)\Delta}
(\rho_\varepsilon u_\varepsilon)(s)\,ds,\\
u_\varepsilon(t)
={}&e^{\varepsilon t\Delta}\mathring u_\varepsilon
-\int_0^t
e^{\varepsilon(t-s)\Delta}
(u_\varepsilon\cdot\nabla u_\varepsilon)(s)\,ds+\int_0^t
e^{\varepsilon(t-s)\Delta}
A_\sigma[\rho_\varepsilon,u_\varepsilon](s)\,ds.
\end{aligned}
\]
We apply the contraction mapping theorem in
\[
C([0,T];H^m\cap W^{1,1})
\times
C([0,T];L^\infty\cap\dot H^{m+1}).
\]

To estimate the density flux in $H^m$, we write
$\rho u=\rho Su+\rho(1-S)u$.
For $\rho Su$, we use Leibniz's rule and the low-frequency
bounds in \eqref{eq:frequency-split-full}.
For $\rho(1-S)u$, we use the product estimate
\eqref{eq:homogeneous-product-full} and the high-frequency
bound in \eqref{eq:frequency-split-full}.
Together with the $W^{1,1}$ estimate from Leibniz's rule,
this gives
\[
\begin{aligned}
\|\rho u\|_{H^m}
&\le C\left(
\|u\|_{L^\infty}\|\rho\|_{H^m}
+\|\rho\|_{L^\infty}\|u\|_{\dot H^{m+1}}
\right),\\
\|\rho u\|_{W^{1,1}}
&\le C\|\rho\|_{W^{1,1}}\|u\|_{W^{1,\infty}}.
\end{aligned}
\]

For the velocity transport term, we have
\[
\begin{aligned}
\|u\cdot\nabla u\|_{L^\infty}
&\le \|u\|_{L^\infty}\|\nabla u\|_{L^\infty},\\
\|D^m(u\cdot\nabla u)\|_{L^2}
&\le C\|u\|_{L^\infty}\|u\|_{\dot H^{m+1}}.
\end{aligned}
\]
Indeed, each term in the Leibniz expansion of
$D^m(u\cdot\nabla u)$ is a product of derivatives
of orders $j$ and $m+1-j$, with $0\le j\le m$.
For $j=0$, the bound follows directly from
H\"older's inequality. For $1\le j\le m$, we apply
\eqref{eq:homogeneous-interpolation} with $k=m+1$
to both factors, followed by H\"older's inequality
with exponents $2(m+1)/j$ and $2(m+1)/(m+1-j)$.
The same argument with two velocity fields gives
\[
\|D^m(v\cdot\nabla w)\|_{L^2}
\le C\left(
\|v\|_{L^\infty}\|w\|_{\dot H^{m+1}}
+\|w\|_{L^\infty}\|v\|_{\dot H^{m+1}}
\right).
\]
Since \eqref{eq:embedding-full} controls the
$W^{1,\infty}$ norm of the velocity, these bilinear
bounds also give the corresponding difference estimates
on bounded balls in the solution space.

For $\tau>0$, the heat semigroup satisfies
\[
\|\nabla e^{\tau\Delta}f\|_{H^m}
\le C\tau^{-1/2}\|f\|_{H^m},
\qquad
\|\nabla e^{\tau\Delta}f\|_{W^{1,1}}
\le C\tau^{-1/2}\|f\|_{W^{1,1}},
\]
and
\[
\|D^{m+1}e^{\tau\Delta}f\|_{L^2}
\le C\tau^{-1/2}\|D^mf\|_{L^2}.
\]
Thus the density flux in $H^m\cap W^{1,1}$ and the
velocity transport term in $\dot H^{m+1}$ contribute
a factor
\[
\int_0^t[\varepsilon(t-s)]^{-1/2}\,ds
=2\sqrt{t/\varepsilon}.
\]
In $L^\infty$, contractivity of the heat semigroup
gives a factor $t$ for the velocity transport term.
For the alignment term, \eqref{eq:A-zero-full}
and \eqref{eq:A-high-full} of
Lemma~\ref{lem:alignment-full}, together with bilinearity,
give local Lipschitz continuity from the solution space
at each fixed time into $L^\infty\cap\dot H^{m+1}$.
Its contribution therefore carries a factor $t$
in both velocity norms.

Consequently, on a ball of radius $R$ in the displayed
solution space, the nonlinear part of the integral map
has Lipschitz constant at most
\[
C_R\left(T+\sqrt{T/\varepsilon}\right).
\]
We choose $R$ larger than twice the norm of the initial
data and then, for fixed $\varepsilon>0$, choose $T$
so that this Lipschitz constant is less than $1/2$.
Since the nonlinear part vanishes at the origin and
the heat semigroup is contractive in the initial-data
norms, the integral map sends the ball into itself.
Strong continuity of the free velocity evolution in
$L^\infty$ follows from the uniform continuity of
$\mathring u_\varepsilon$.
The contraction mapping theorem thus gives a local
solution of \eqref{eq:viscous-full}.
Restarting the argument at any later time gives a
lifespan depending only on $\varepsilon$ and an upper
bound for the solution norms at that time.

For fixed $\varepsilon>0$, the mollified data also belong to
the spaces obtained by replacing $m$ with $m+2$. Applying the
same contraction argument at this higher order and using
uniqueness, we obtain the same solution on the common interval
of existence. On each compact subinterval of the lifespan of
the order-$m$ solution, its norms control
$\|\nabla\rho_\varepsilon\|_{L^\infty}$,
$\|\nabla u_\varepsilon\|_{L^\infty}$, and
$\|D^2u_\varepsilon\|_{L^\infty}$.
Applying \eqref{eq:rho-energy-full} and
\eqref{eq:u-energy-full} with $m+2$ in place of $m$,
Gronwall's inequality bounds the higher-order norms on that
subinterval. The restart argument therefore propagates this
additional regularity throughout the order-$m$ lifespan and
justifies the energy estimates below. The parabolic maximum principle applied to
the density equation gives $\rho_\varepsilon\ge0$.
We may therefore apply Lemma~\ref{lem:mass-maximum}
to the viscous system. By \eqref{eq:mass-maximum-full}
and the definition of the mollified data,
\[
\|\rho_\varepsilon(t)\|_{L^1}
=\|\mathring\rho_\varepsilon\|_{L^1}
=\|\mathring\rho\|_{L^1},
\qquad
\|u_\varepsilon(t)\|_{L^\infty}
\le\|\mathring u_\varepsilon\|_{L^\infty}
\le\|\mathring u\|_{L^\infty}.
\]

Let $T$ be the time in \eqref{eq:common-apriori-time}
computed from $(\mathring\rho,\mathring u)$.
Since mollification does not increase any of the
initial-data norms, Corollary~\ref{cor:common-apriori-bound}
gives \eqref{eq:common-apriori-bound} for every
$t\le T$ in the lifespan of each viscous solution,
with a bound independent of $\varepsilon$.
For each fixed $\varepsilon>0$, the restart time
therefore has a positive lower bound throughout this
interval. Hence every viscous solution extends to
$[0,T]$, and
\begin{equation}\label{eq:uniform-viscous-full}
\sup_{0<\varepsilon\le1}\sup_{0\le t\le T}
\left(
\|\rho_\varepsilon(t)\|_{H^m}
+\|\rho_\varepsilon(t)\|_{W^{1,1}}
+\|u_\varepsilon(t)\|_{L^\infty}
+\|u_\varepsilon(t)\|_{\dot H^{m+1}}
\right)<\infty.
\end{equation}

\medskip
\noindent\emph{Compactness and mass at infinity.}
The equations, the product estimates, and
\eqref{eq:uniform-viscous-full} imply
\begin{equation}\label{eq:time-bounds-full}
\sup_{0<\varepsilon\le1}\sup_{0\le t\le T}
\left(
\|\partial_t\rho_\varepsilon(t)\|_{H^{m-2}}
+\|\partial_tu_\varepsilon(t)\|_{L^\infty}
\right)<\infty.
\end{equation}
For the density, the transport term is bounded
in $H^{m-1}$ and the diffusion term in $H^{m-2}$.
For the velocity, the transport and alignment
terms are uniformly bounded in $L^\infty$,
and \eqref{eq:embedding-full} gives a uniform
bound for
$\varepsilon\|\Delta u_\varepsilon\|_{L^\infty}$.

On every bounded set, the velocities are also
uniformly bounded in $H^{m+1}$.
Indeed, split $u_\varepsilon$ into
$Su_\varepsilon+(1-S)u_\varepsilon$ and use
\eqref{eq:frequency-split-full}.

Choose $0<\delta<1$ such that
$m-\delta>n/2+1$.
Rellich compactness on nested bounded sets,
interpolation with \eqref{eq:time-bounds-full},
and a diagonal extraction give a subsequence,
still indexed by $\varepsilon$, for which
\[
\rho_\varepsilon\longrightarrow\rho
\quad\text{in }C([0,T];H^{m-\delta}_{\mathrm{loc}}),
\qquad
u_\varepsilon\longrightarrow u
\quad\text{in }C([0,T];H^{m+1-\delta}_{\mathrm{loc}}).
\]
Here the time derivative bounds give
equicontinuity in lower-order spaces, and
interpolation with the uniform higher-order
bounds gives equicontinuity in the displayed
spaces. Sobolev embedding then yields
\begin{equation}\label{eq:local-convergence-full}
\begin{aligned}
\rho_\varepsilon&\longrightarrow\rho
&&\text{in }C([0,T];C^1_{\mathrm{loc}}),\\
u_\varepsilon&\longrightarrow u
&&\text{in }C([0,T];C^2_{\mathrm{loc}}).
\end{aligned}
\end{equation}
These local convergences are used to identify
the limit; the solution spaces remain the
Sobolev spaces stated in the theorem.

To obtain global $L^1$ convergence of the
densities, we control their mass at infinity.
Let $0\le\zeta\le1$ be smooth, equal to zero
on the unit ball and one outside the ball of
radius two. Testing the viscous density
equation against $\zeta(x/L)$ gives
\[
\begin{aligned}
\frac{d}{dt}
\int_{\R^n}\zeta(x/L)\rho_\varepsilon(x,t)\,dx
={}&
\frac1L\int_{\R^n}
\nabla\zeta(x/L)\cdot u_\varepsilon(x,t)
\rho_\varepsilon(x,t)\,dx\\
&+\frac{\varepsilon}{L^2}
\int_{\R^n}\Delta\zeta(x/L)
\rho_\varepsilon(x,t)\,dx.
\end{aligned}
\]
The test can first be multiplied by an additional
compact cutoff and that cutoff subsequently
removed. Since mass and velocity are uniformly
bounded, for $L\ge1$ we obtain
\begin{equation}\label{eq:tightness-full}
\begin{aligned}
\sup_{0\le t\le T}
\int_{|x|>2L}\rho_\varepsilon(x,t)\,dx
\le{}&
\int_{|x|>L}\mathring\rho_\varepsilon(x)\,dx\\
&+
CT\|\mathring\rho\|_{L^1}
\left(
\frac{\|\mathring u\|_{L^\infty}}L+\frac1{L^2}
\right).
\end{aligned}
\end{equation}
For $L>1$, the support property of the mollifier
implies
\[
\int_{|x|>L}\mathring\rho_\varepsilon(x)\,dx
\le
\int_{|x|>L-1}\mathring\rho(x)\,dx.
\]
The right-hand side of
\eqref{eq:tightness-full} therefore tends to
zero uniformly in $\varepsilon$ as $L\to\infty$.
Fatou's lemma gives the same tail control for
$\rho$.

On every fixed ball, convergence in
\eqref{eq:local-convergence-full} implies
uniform-in-time $L^1$ convergence.
Outside that ball, the $L^1$ difference is
bounded by the sum of the two density tails.
Consequently,
\begin{equation}\label{eq:L1-convergence-full}
\rho_\varepsilon\longrightarrow\rho
\qquad\text{in }C([0,T];L^1).
\end{equation}
In particular, no mass is lost at infinity, and
\[
\|\rho(t)\|_{L^1}=\|\mathring\rho\|_{L^1}.
\]
This argument does not require a finite first moment.

\medskip
\noindent\emph{The nonlocal term and the limit equations.}
Fix a compact set of observation points $x$.
For sufficiently large $L$, the part of the
alignment integral with $|y|>L$ satisfies
\[
\begin{aligned}
&\left|
\int_{|y|>L}
\frac{
\bigl(u_\varepsilon(y,t)-u_\varepsilon(x,t)\bigr)
\rho_\varepsilon(y,t)}
{|x-y|^\sigma}\,dy
\right|\\
&\qquad\le
CL^{-\sigma}
\|\mathring\rho\|_{L^1}
\|\mathring u\|_{L^\infty},
\end{aligned}
\]
uniformly in $x,t,\varepsilon$.
The same estimate holds for the limit.

On $|y|\le L$, the factors converge uniformly
on the relevant compact sets by
\eqref{eq:local-convergence-full}.
Moreover,
\[
\sup_{x\text{ in a fixed compact set}}
\int_{|y|\le L}|x-y|^{-\sigma}\,dy<\infty,
\]
because $\sigma<n$.
Thus the integrals over $|y|\le L$ converge
uniformly in $x$ and $t$.
First letting $\varepsilon\to0$ and then
$L\to\infty$, we conclude that
\begin{equation}\label{eq:A-limit-full}
A_\sigma[\rho_\varepsilon,u_\varepsilon]
\longrightarrow A_\sigma[\rho,u]
\quad\text{locally uniformly in space and time}.
\end{equation}

The transport terms pass to the limit by
\eqref{eq:local-convergence-full}.
The viscosity terms tend to zero in
distributions: after moving the Laplacian onto
a compactly supported test function, they
are bounded by a constant times $\varepsilon$.
Hence the limit solves the Euler--alignment
system with the prescribed initial data.
Nonnegativity and the velocity maximum bound
also pass to the limit.

Weak compactness for the Sobolev derivatives,
and Fatou's lemma for $\nabla\rho$, give
\begin{equation}\label{eq:limit-bounds-full}
\begin{aligned}
\rho&\in L^\infty(0,T;H^m\cap W^{1,1}),\\
u&\in L^\infty(0,T;L^\infty\cap\dot H^{m+1}).
\end{aligned}
\end{equation}
These bounds hold at every time for the
locally continuous representatives obtained
in \eqref{eq:local-convergence-full}.
Indeed, at any fixed time, distributional
convergence and weak lower semicontinuity
give the Sobolev bounds, while local convergence
of $\nabla\rho_\varepsilon$ and Fatou's lemma
give its $L^1$ bound.

The right-hand sides of the limit equations
are locally continuous in space and time,
by \eqref{eq:local-convergence-full} and
\eqref{eq:A-limit-full}.
Thus the equations hold classically.

\medskip
\noindent\emph{Strong continuity in time.}
We justify continuity at the highest Sobolev
order by a transport argument, rather than
inferring it from weak compactness.

Suppose $p=1$ or $p=2$,
$f\in L^\infty(0,T;L^p)$, and
\begin{equation}\label{eq:linear-transport-full}
\partial_t f+u\cdot\nabla f=g,
\qquad
g\in L^1(0,T;L^p),
\end{equation}
in distributions, with initial trace
$f(0)=f_0\in L^p$.
Assume that $u$ is bounded and uniformly
Lipschitz in space on $[0,T]$.
Then $f$ has a representative satisfying
\begin{equation}\label{eq:linear-continuity-full}
f\in C([0,T];L^p).
\end{equation}
The assertion also holds for vector-valued functions.

To prove this, let $J_h$ be convolution with
a standard spatial mollifier $\eta_h$.
The commutator
\[
r_h=u\cdot\nabla J_hf-J_h(u\cdot\nabla f)
\]
can be written as
\[
\begin{aligned}
r_h(x)
={}&
\int_{\R^n}\nabla\eta_h(z)\cdot
\bigl(u(x)-u(x-z)\bigr)f(x-z)\,dz\\
&+
\int_{\R^n}\eta_h(z)
(\nabla\cdot u)(x-z)f(x-z)\,dz.
\end{aligned}
\]
Lipschitz continuity of $u$ therefore gives
\begin{equation}\label{eq:transport-commutator-full}
\|r_h(t)\|_{L^p}
\le
C\|\nabla u(t)\|_{L^\infty}\|f(t)\|_{L^p},
\qquad
r_h\longrightarrow0
\quad\text{in }L^1(0,T;L^p).
\end{equation}
For the convergence, first take a smooth $f$.
Using the original commutator expression,
\[
\|r_h(t)\|_{L^p}
\le
Ch\|\nabla u(t)\|_{L^\infty}
\|\nabla f(t)\|_{L^p}.
\]
Approximation in $L^p$, the uniform commutator
bound, and dominated convergence in time
then prove the assertion for general $f$.

The mollified equation is
\[
\partial_tJ_hf+u\cdot\nabla J_hf=J_hg+r_h.
\]
For fixed $h$, every term on the right-hand
side after solving for $\partial_tJ_hf$
belongs to $L^1(0,T;L^p)$.
Consequently,
$J_hf\in W^{1,1}(0,T;L^p)$, with initial
value $J_hf_0$ determined by the
distributional trace.

Applying the $L^p$ transport estimate to
$J_hf-J_kf$ gives
\[
\begin{aligned}
\|J_hf-J_kf\|_{C([0,T];L^p)}
\le C_T\Bigl(
&\|J_hf_0-J_kf_0\|_{L^p}\\
&+\|J_hg-J_kg\|_{L^1(0,T;L^p)}\\
&+\|r_h\|_{L^1(0,T;L^p)}
+\|r_k\|_{L^1(0,T;L^p)}
\Bigr).
\end{aligned}
\]
This estimate follows by energy estimates
for $p=2$ and convex regularization for $p=1$,
using spatial cutoffs in both cases.
The constant depends on
$\int_0^T\|\nabla u(t)\|_{L^\infty}\,dt$.
The right-hand side tends to zero as
$h,k\to0$, so $J_hf$ is Cauchy in
$C([0,T];L^p)$.
Its limit is the required representative of $f$,
including at both time endpoints.

We now apply this argument with $p=2$ to
\eqref{eq:rho-differentiated-full} for
$|\alpha|\le m$.
The commutator and product estimates used to
prove \eqref{eq:rho-energy-full} show that
the source belongs to $L^\infty(0,T;L^2)$.
The initial trace is
$\partial^\alpha\mathring\rho$:
local convergence identifies the initial
trace of $\rho$ in distributions, and
distributional differentiation preserves it.
Therefore,
\begin{equation}\label{eq:rho-strong-full}
\rho\in C([0,T];H^m).
\end{equation}

For $|\alpha|=m+1$, apply the same argument
to \eqref{eq:u-differentiated-full}.
By \eqref{eq:A-high-full} and the velocity
commutator estimate, its source belongs to
$L^\infty(0,T;L^2)$, and its initial trace is
$\partial^\alpha\mathring u$.
Hence
\begin{equation}\label{eq:u-strong-derivatives-full}
D^{m+1}u\in C([0,T];L^2).
\end{equation}
For the zero-order velocity norm, the equation
and \eqref{eq:A-zero-full} imply
\[
\begin{aligned}
\|\partial_tu(t)\|_{L^\infty}
\le{}&
\|u(t)\|_{L^\infty}\|\nabla u(t)\|_{L^\infty}\\
&+
C\bigl(
\|\rho(t)\|_{L^\infty}+\|\rho(t)\|_{L^1}
\bigr)\|u(t)\|_{L^\infty}
\le C_T.
\end{aligned}
\]
Integrating at each spatial point and taking
the supremum yields
\begin{equation}\label{eq:u-strong-zero-full}
\|u(t)-u(s)\|_{L^\infty}\le C_T|t-s|.
\end{equation}
Together with
\eqref{eq:u-strong-derivatives-full}, this proves
\[
u\in C([0,T];L^\infty\cap\dot H^{m+1}).
\]

Finally, apply the transport argument with
$p=1$ to
\[
\partial_t\rho+u\cdot\nabla\rho
=-\rho\nabla\cdot u
\]
and to \eqref{eq:rho-gradient-full}.
Their source terms belong to
$L^\infty(0,T;L^1)$ because
$\rho,\nabla\rho\in L^1$ and
$\nabla u,D^2u$ are bounded.
The initial traces are $\mathring\rho$
and $\nabla\mathring\rho$, respectively.
Thus
\begin{equation}\label{eq:rho-W11-continuous-full}
\rho\in C([0,T];W^{1,1}).
\end{equation}

No strong convergence of the highest
Sobolev norms of the viscous approximations
has been assumed.
The same mollified transport argument
justifies the integrated a priori inequalities
\eqref{eq:rho-energy-full},
\eqref{eq:u-energy-full}, and
\eqref{eq:rho-W11-full} for the limit solution.

\medskip
\noindent\emph{Eulerian uniqueness.}
Let $(\rho,u)$ and
$(\widetilde\rho,\widetilde u)$ be two solutions
in the stated class on $[0,T]$, with the same
initial data. Set
\[
h=\rho-\widetilde\rho,
\qquad
w=u-\widetilde u.
\]
Their difference equations are
\begin{equation}\label{eq:differences-full}
\begin{aligned}
\partial_t h+\nabla\cdot(uh)
&=-\nabla\cdot(\widetilde\rho w),\\
\partial_t w+u\cdot\nabla w
&=-w\cdot\nabla\widetilde u
+A_\sigma[h,u]+A_\sigma[\widetilde\rho,w].
\end{aligned}
\end{equation}
Constants below depend only on bounds for
the two solutions on $[0,T]$.

The conservative $L^1$ estimate for the
density difference gives
\[
\begin{aligned}
\frac{d}{dt}\|h\|_{L^1}
&\le
\|\nabla\widetilde\rho\|_{L^1}\|w\|_{L^\infty}
+\|\widetilde\rho\|_{L^1}
\|\nabla\cdot w\|_{L^\infty}\\
&\le C_T\|w\|_{W^{1,\infty}}.
\end{aligned}
\]
Writing the same equation in nonconservative
form gives
\[
\partial_t h+u\cdot\nabla h
=-(\nabla\cdot u)h
-w\cdot\nabla\widetilde\rho
-\widetilde\rho\,\nabla\cdot w,
\]
and hence
\[
\frac{d}{dt}\|h\|_{L^\infty}
\le
C_T\left(
\|h\|_{L^\infty}+\|w\|_{W^{1,\infty}}
\right).
\]

The estimate \eqref{eq:A-first-full}, which
also holds for signed densities, gives
\[
\begin{aligned}
&\|A_\sigma[h,u]
+A_\sigma[\widetilde\rho,w]\|_{W^{1,\infty}}\\
&\qquad\le
C\bigl(\|h\|_{L^1}+\|h\|_{L^\infty}\bigr)
\|u\|_{W^{1,\infty}}\\
&\qquad\quad+
C\bigl(
\|\widetilde\rho\|_{L^1}
+\|\widetilde\rho\|_{L^\infty}
\bigr)\|w\|_{W^{1,\infty}}\\
&\qquad\le
C_T\left(
\|h\|_{L^1}+\|h\|_{L^\infty}
+\|w\|_{W^{1,\infty}}
\right).
\end{aligned}
\]
Differentiate the velocity difference equation
once. Besides the differentiated alignment
term, the additional products are bounded by
\[
C\bigl(
\|\nabla u\|_{L^\infty}
+\|\nabla\widetilde u\|_{L^\infty}
\bigr)\|\nabla w\|_{L^\infty}
+
C\|D^2\widetilde u\|_{L^\infty}\|w\|_{L^\infty}.
\]
The $L^\infty$ transport estimates for $w$
and $\nabla w$ therefore imply
\[
\frac{d}{dt}\|w\|_{W^{1,\infty}}
\le
C_T\left(
\|h\|_{L^1}+\|h\|_{L^\infty}
+\|w\|_{W^{1,\infty}}
\right).
\]
These inequalities hold in integrated form.
They can be justified by spatial mollification,
with convex regularization for the $L^1$ norm
and the maximum principle for the supremum norms.
In particular, no differentiability of the
supremum norms is assumed.

Since $h(0)=w(0)=0$, summing gives
\[
\begin{aligned}
&\|h(t)\|_{L^1}+\|h(t)\|_{L^\infty}
+\|w(t)\|_{W^{1,\infty}}\\
&\qquad\le
C_T\int_0^t
\left(
\|h(s)\|_{L^1}+\|h(s)\|_{L^\infty}
+\|w(s)\|_{W^{1,\infty}}
\right)\,ds.
\end{aligned}
\]
Gronwall's inequality proves $h=w=0$.
Thus uniqueness follows entirely from
Eulerian estimates.

\medskip
\noindent\emph{Positivity, moments, and conservation laws.}
The regularity already proved implies that
$u$ is bounded and Lipschitz in space, with
bounded continuous second derivatives.
Its flow satisfies
\[
\partial_tX(a,t)=u(X(a,t),t),
\qquad X(a,0)=a.
\]
Bounded velocity prevents escape to infinity,
and solving the characteristic equation backwards
shows that $X(\cdot,t)$ maps $\R^n$ onto itself.
Along the flow, the continuity equation gives
\begin{equation}\label{eq:density-flow-full}
\rho(X(a,t),t)
=
\mathring\rho(a)
\exp\left(
-\int_0^t\nabla\cdot u(X(a,s),s)\,ds
\right).
\end{equation}
This proves preservation of nonnegativity.
If $\mathring\rho(a)>0$ for every $a$, then
$\rho(x,t)>0$ for every $x$ throughout the
lifespan.

The Jacobian equation also gives
\[
\rho(X(a,t),t)\det D_aX(a,t)=\mathring\rho(a).
\]
This recovers conservation of mass, consistently
with \eqref{eq:L1-convergence-full}.
Moreover,
\[
|X(a,t)-a|\le t\|\mathring u\|_{L^\infty}.
\]
Consequently, whenever the initial first
moment is finite,
\[
\int_{\R^n}|x|\rho(x,t)\,dx
\le
\int_{\R^n}|a|\mathring\rho(a)\,da
+t\|\mathring\rho\|_{L^1}\|\mathring u\|_{L^\infty}.
\]
The flow is used here for positivity and
conservation properties, not for uniqueness.

For total momentum, the equations imply
\[
\partial_t(\rho u)+\nabla\cdot(\rho u\otimes u)
=\rho A_\sigma[\rho,u].
\]
The alignment contribution is absolutely
integrable, since
\[
\begin{aligned}
&\iint_{\R^n\times\R^n}
\frac{\rho(x,t)\rho(y,t)|u(y,t)-u(x,t)|}
{|x-y|^\sigma}\,dy\,dx\\
&\qquad\le
2\|u(t)\|_{L^\infty}\|\rho(t)\|_{L^1}
\left(
\frac{|\mathbb S^{n-1}|}{n-\sigma}
\|\rho(t)\|_{L^\infty}
+\|\rho(t)\|_{L^1}
\right).
\end{aligned}
\]
Interchanging $x$ and $y$ therefore yields
\[
\int_{\R^n}\rho(x,t)A_\sigma[\rho,u](x,t)\,dx=0.
\]
Integrating the momentum equation with spatial
cutoffs and then removing them gives
\[
\int_{\R^n}\rho(x,t)u(x,t)\,dx
=
\int_{\R^n}\mathring\rho(x)\mathring u(x)\,dx.
\]
Indeed, the transport boundary terms vanish
because $\rho|u|^2\in L^1$, and the alignment
term is absolutely integrable in space and
time on every compact interval.
This conservation identity is asserted for
the inviscid solution; conservation of momentum
for the viscous approximations was not used.

The construction time depends only on the
initial norms and on $n,m,\sigma$.
This proves the local existence assertion.
\end{proof}

\begin{remark}[Choice of the velocity space]\leanref{Joint/TailThreshold.lean\#L51}
Even for smooth, compactly supported initial data, the alignment
term can have a tail of order $|x|^{-\sigma}$ when the initial
total momentum is nonzero. This tail is not square integrable
if $2\sigma\le n$, which motivates the use of
$L^\infty\cap\dot H^{m+1}$ for the velocity.

\leanref{Joint/BaseData.lean\#L175}If $n/2<\sigma<n$, the local theory also holds in the
inhomogeneous space $H^{m+1}$. Indeed, the kernel is integrable
near the origin and square integrable away from it. Since
$\rho u\in L^1\cap L^2$, Young's inequality gives
$K*(\rho u)\in L^2$. The transport equation
\[
(\partial_t+u\cdot\nabla)u+(K*\rho)u=K*(\rho u)
\]
then propagates $u\in C([0,T];L^2)$ for $\mathring u\in L^2$.
Together with \eqref{eq:local-class-full}, this gives
$u\in C([0,T];H^{m+1})$ for $\mathring u\in H^{m+1}$.
\end{remark}

\subsection{Continuation criterion}

\begin{proof}[Proof of \eqref{eq:continuation-full}]
Suppose that $T_*<\infty$ and
\begin{equation}\label{eq:finite-integral-full}
\int_0^{T_*}\|\nabla u(t)\|_{L^\infty}\,dt<\infty.
\end{equation}
We show that all the norms needed for local
existence remain bounded on $[0,T_*)$.
The local existence theorem will then allow
us to extend the solution beyond $T_*$.

Fix $0<T<T_*$. Throughout the proof, $C_*$ denotes a
constant independent of $T$, whose value may depend only on $n$, $m$, $\sigma$,
the initial norms, $T_*$, and the integral in
\eqref{eq:finite-integral-full}.

By Lemma~\ref{lem:mass-maximum} and \eqref{eq:rho-infty-full},
for every $0\le t\le T$ we have
\begin{equation}\label{eq:continuation-basic-full}
\begin{aligned}
\|\rho(t)\|_{L^1}
&=\|\mathring\rho\|_{L^1},\\
\|u(t)\|_{L^\infty}
&\le\|\mathring u\|_{L^\infty},\\
\|\rho(t)\|_{L^\infty}
&\le
\|\mathring\rho\|_{L^\infty}
\exp\left(
C\int_0^{T_*}\|\nabla u(s)\|_{L^\infty}\,ds
\right)
\le C_*.
\end{aligned}
\end{equation}

\medskip
\noindent\emph{The first derivative of the density
and the second derivatives of the velocity.}
We estimate these quantities together.
Using the uniform bound for $\|\rho(s)\|_{L^\infty}$ from
\eqref{eq:continuation-basic-full} in
\eqref{eq:rho-gradient-infty-full}, we obtain
\begin{equation}\label{eq:P-continuation-full}
\begin{aligned}
\|\nabla\rho(t)\|_{L^\infty}
\le{}&
\|\nabla\mathring\rho\|_{L^\infty}\\
&+C\int_0^t
\|\nabla u(s)\|_{L^\infty}
\|\nabla\rho(s)\|_{L^\infty}\,ds\\
&+C_*\int_0^t\|D^2u(s)\|_{L^\infty}\,ds.
\end{aligned}
\end{equation}

Differentiating the velocity equation with respect to $x_i$ and $x_j$
gives
\[
\begin{aligned}
(\partial_t+u\cdot\nabla)\partial_{ij}u
={}&\partial_{ij}A_\sigma[\rho,u]
-(\partial_{ij}u)\cdot\nabla u\\
&-(\partial_i u)\cdot\nabla\partial_j u
-(\partial_j u)\cdot\nabla\partial_i u.
\end{aligned}
\]
The last three terms are bounded in $L^\infty$ by
$C\|\nabla u\|_{L^\infty}\|D^2u\|_{L^\infty}$.
Moreover, \eqref{eq:A-second-full} and
\eqref{eq:continuation-basic-full} imply
\[
\begin{aligned}
\|D^2A_\sigma[\rho,u]\|_{L^\infty}
\le{}&
C_*\|D^2u\|_{L^\infty}
+C\|\nabla u\|_{L^\infty}
\|\nabla\rho\|_{L^\infty}+C_*\bigl(1+\|\nabla u\|_{L^\infty}\bigr).
\end{aligned}
\]
Formally, integrating along the characteristics of $u$ and taking the
spatial supremum, we obtain
\begin{equation}\label{eq:H-continuation-full}
\begin{aligned}
\|D^2u(t)\|_{L^\infty}
\le{}&
\|D^2\mathring u\|_{L^\infty}\\
&+C_*\int_0^t
\bigl(1+\|\nabla u(s)\|_{L^\infty}\bigr)
\|D^2u(s)\|_{L^\infty}\,ds\\
&+C_*\int_0^t
\|\nabla u(s)\|_{L^\infty}
\|\nabla\rho(s)\|_{L^\infty}\,ds\\
&+C_*\int_0^t
\bigl(1+\|\nabla u(s)\|_{L^\infty}\bigr)\,ds.
\end{aligned}
\end{equation}
By \eqref{eq:finite-integral-full}, the coefficient
$C_*\|\nabla u(s)\|_{L^\infty}$ multiplying
$\|\nabla\rho(s)\|_{L^\infty}$ belongs to $L^1(0,T_*)$.

We justify the passage from the distributional equations for
$\nabla\rho$ and $D^2u$ to the $L^\infty$ estimates
\eqref{eq:P-continuation-full} and \eqref{eq:H-continuation-full}.
Fix $T<T_*$. Strong continuity in the Sobolev
spaces and the embeddings
\eqref{eq:embedding-full} imply that
$\nabla\rho$ and $D^2u$ are bounded and uniformly
continuous in space, uniformly for $t\in[0,T]$.
The differentiated equations hold in distributions,
and their source terms belong to
$L^\infty(0,T;L^\infty)$.

For either $f=\nabla\rho$ or $f=D^2u$, let
$J_h$ denote spatial mollification.
The transport commutator from
\eqref{eq:transport-commutator-full} satisfies
\[
\|u\cdot\nabla J_hf-J_h(u\cdot\nabla f)\|_{L^\infty}
\le
C\|\nabla u(t)\|_{L^\infty}
\sup_{|z|\le h}
\|f(\cdot-z,t)-f(\cdot,t)\|_{L^\infty}.
\]
Indeed, in its integral representation we may
replace $f(x-z,t)$ by $f(x-z,t)-f(x,t)$:
the terms multiplying $f(x,t)$ cancel.
The estimate then follows from
$|u(x,t)-u(x-z,t)|
\le |z|\|\nabla u(t)\|_{L^\infty}$.

The right-hand side tends to zero uniformly
on $[0,T]$.
Applying the $L^\infty$ transport estimate to
the mollified equations and letting $h\to0$
therefore proves
\eqref{eq:P-continuation-full} and
\eqref{eq:H-continuation-full}.
No boundedness of third derivatives of $u$
or second derivatives of $\rho$ is required.

Adding these two inequalities gives
\[
\begin{aligned}
1+\|\nabla\rho(t)\|_{L^\infty}
+\|D^2u(t)\|_{L^\infty}&\le
1+\|\nabla\mathring\rho\|_{L^\infty}
+\|D^2\mathring u\|_{L^\infty}\\
&\quad+
C_*\int_0^t
\bigl(1+\|\nabla u(s)\|_{L^\infty}\bigr)
\bigl(
1+\|\nabla\rho(s)\|_{L^\infty}
+\|D^2u(s)\|_{L^\infty}
\bigr)\,ds.
\end{aligned}
\]
Since
\[
\int_0^{T_*}
\bigl(1+\|\nabla u(s)\|_{L^\infty}\bigr)\,ds
<\infty,
\]
Gronwall's inequality yields
\begin{equation}\label{eq:PH-bounded-full}
\sup_{0\le t<T_*}
\left(
\|\nabla\rho(t)\|_{L^\infty}
+\|D^2u(t)\|_{L^\infty}
\right)
\le C_*.
\end{equation}
The constant is independent of $T<T_*$,
so the bound holds throughout $[0,T_*)$.

\medskip
\noindent\emph{The Sobolev norms.}
Returning to \eqref{eq:rho-energy-full}
and using \eqref{eq:continuation-basic-full}
and \eqref{eq:PH-bounded-full}, we obtain
\[
\frac{d}{dt}\|\rho\|_{H^m}
\le
C\|\nabla u\|_{L^\infty}\|\rho\|_{H^m}
+C_*\|u\|_{\dot H^{m+1}}.
\]
Similarly, \eqref{eq:u-energy-full} gives
\[
\begin{aligned}
\frac{d}{dt}\|u\|_{\dot H^{m+1}}
\le{}&
C_*\bigl(1+\|\nabla u\|_{L^\infty}\bigr)
\|u\|_{\dot H^{m+1}}+
C\|\nabla u\|_{L^\infty}\|\rho\|_{H^m}
+C_*.
\end{aligned}
\]
Adding and integrating, we find
\[
\begin{aligned}
1+\|\rho(t)\|_{H^m}+\|u(t)\|_{\dot H^{m+1}}&\le
1+\|\mathring\rho\|_{H^m}
+\|\mathring u\|_{\dot H^{m+1}}\\
&\quad+
C_*\int_0^t
\bigl(1+\|\nabla u(s)\|_{L^\infty}\bigr)
\bigl(
1+\|\rho(s)\|_{H^m}
+\|u(s)\|_{\dot H^{m+1}}
\bigr)\,ds.
\end{aligned}
\]
Another application of Gronwall's inequality gives
\[
\sup_{0\le t<T_*}
\left(
\|\rho(t)\|_{H^m}
+\|u(t)\|_{\dot H^{m+1}}
\right)
\le C_*.
\]

It remains to control $\|\nabla\rho(t)\|_{L^1}$.
By \eqref{eq:rho-W11-full}, mass conservation,
and \eqref{eq:PH-bounded-full},
\[
\begin{aligned}
\|\nabla\rho(t)\|_{L^1}
\le{}&
\|\nabla\mathring\rho\|_{L^1}+
C\int_0^t
\|\nabla u(s)\|_{L^\infty}
\|\nabla\rho(s)\|_{L^1}\,ds
+C_*t.
\end{aligned}
\]
Since $0\leq t \leq T<T_*<\infty$, Gronwall's inequality gives
\[
\sup_{0\le t<T_*}\|\nabla\rho(t)\|_{L^1}
\le
\bigl(\|\nabla\mathring\rho\|_{L^1}+C_*T_*\bigr)
\exp\!\left(
C\int_0^{T_*}\|\nabla u(s)\|_{L^\infty}\,ds
\right)
<\infty,
\]
where the last inequality follows from \eqref{eq:finite-integral-full}.
Combining all the estimates, we have proved
\begin{equation}\label{eq:continuation-norms-full}
\sup_{0\le t<T_*}
\left(
\|\rho(t)\|_{H^m}
+\|\rho(t)\|_{W^{1,1}}
+\|u(t)\|_{L^\infty}
+\|u(t)\|_{\dot H^{m+1}}
\right)
\le C_*.
\end{equation}

\medskip
\noindent\emph{Extension beyond $T_*$.}
By \eqref{eq:continuation-norms-full} and the local existence theorem,
the solution can be restarted at any $t_0<T_*$ for a time
$\tau>0$ independent of $t_0$.
Choosing $t_0$ so that $t_0+\tau>T_*$ and using uniqueness on
$[t_0,T_*)$, we obtain an extension beyond $T_*$,
contradicting maximality.
Hence, if $T_*<\infty$, then
\[
\int_0^{T_*}\|\nabla u(t)\|_{L^\infty}\,dt=\infty,
\]
which proves \eqref{eq:continuation-full}.
\end{proof}

\section{Finite-time breakdown}\label{sec:breakdown}

Throughout this section, $(\rho,u)$ is the maximal-existence solution provided by Theorem~\ref{thm:local-full-range},
with initial data satisfying the assumptions of
Theorem~\ref{thm:pointwise}. We set
\begin{equation}\label{eq:b}
b(x,t)=(K*\rho)(x,t)
=\int_{\R^n}\frac{\rho(y,t)}{|x-y|^\sigma}\,dy.
\end{equation}
By \eqref{eq:convolution-full}, $b$ is nonnegative and
uniformly bounded on every compact interval $[0,T]$, $T<T_*$.

\subsection{Preservation of symmetry and invariance of the half-spaces}

For $j\in\{1,\ldots,n\}$, let $S_j$ denote the reflection which
reverses the $j$th coordinate and leaves the other coordinates
unchanged. That is,
\[
S_j(x_1,\ldots,x_n)
=
(x_1,\ldots,x_{j-1},-x_j,x_{j+1},\ldots,x_n).
\]
Write $H_j=\{x\in\R^n:x_j>0\}$.

\begin{lemma}\label{lem:symmetry-flow}\leanref{EAS/ClassicalParity.lean\#L23}
Under the parity assumptions of Theorem~\ref{thm:pointwise},
these parities persist throughout $[0,T_*)$. The characteristic
flow $X$ maps each $H_j$ onto itself. Moreover,
\begin{equation}\label{eq:origin-symmetry}
u(0,t)=0,
\qquad \partial_j u_i(0,t)=0\quad\text{if }i\ne j.
\end{equation}
\end{lemma}

\begin{proof}
Fix $j$ and define
\[
\widetilde\rho(x,t)=\rho(S_jx,t),
\qquad
\widetilde u(x,t)=S_ju(S_jx,t).
\]
The chain rule gives
\[
\partial_t\widetilde\rho+\nabla\cdot(\widetilde\rho\,\widetilde u)
=\bigl(\partial_t\rho+\nabla\cdot(\rho\, u)\bigr)(S_jx,t)
\]
and
\[
\partial_t\widetilde u+\widetilde u\cdot\nabla\widetilde u
=S_j\bigl(\partial_tu+u\cdot\nabla u\bigr)(S_jx,t).
\]
Using the change of variables $y=S_jz$, together with
$|\det S_j|=1$, $S_j^2=I$, and
$|x-S_jz|=|S_jx-z|$, we obtain
\[
A_\sigma[\widetilde\rho,\widetilde u](x,t)
=S_jA_\sigma[\rho,u](S_jx,t).
\]
Thus the reflected fields $(\widetilde\rho,\widetilde u)$
solve the same system in the same class, with the same
initial data. Theorem~\ref{thm:local-full-range} implies
that they coincide with $(\rho,u)$. Hence the evenness
of $\mathring\rho$ and $\mathring u_i$ for $i\ne j$,
and the oddness of $\mathring u_j$, with respect to $x_j$
are preserved throughout the lifespan.

In particular,
\[
u_j(S_jx,t)=-u_j(x,t).
\]
If $x_j=0$, then $S_jx=x$, so this identity gives
$u_j(x,t)=-u_j(x,t)$. Hence
\begin{equation}\label{eq:velocity-on-hyperplane}
u_j(x,t)=0
\qquad\text{on }\{x_j=0\}.
\end{equation}
Since this holds for every $j$, we obtain $u(0,t)=0$.
Moreover, differentiating the restriction
$u_j|_{\{x_j=0\}}=0$ in any coordinate direction
$i\ne j$ gives
\[
\partial_i u_j(0,t)=0.
\]

We next show that the flow maps each half-space
$H_j$ onto itself.

On a fixed compact
interval $[0,T]$, the bounded Lipschitz velocity generates a
global spatial flow and a backward flow. Both preserve this
hyperplane. More explicitly, the mean value theorem gives
\[
|u_j(x,t)|\le\|\partial_j u_j(t)\|_{L^\infty}|x_j|.
\]
Therefore, for a trajectory starting at $a\in H_j$,
as long as $X_j(a,t)>0$, we have
\[
\frac{d}{dt}X_j(a,t)
=u_j(X(a,t),t)
\ge -\|\partial_j u_j(t)\|_{L^\infty}X_j(a,t).
\]
Suppose that $\tau<T_*$ is the first time at which
$X_j(a,\tau)=0$. Multiplying the preceding inequality
by the integration factor
and integrating in time gives
\[
X_j(a,t)\ge a_j
\exp\left(-\int_0^t
\|\partial_j u_j(s)\|_{L^\infty}\,ds\right),
\qquad 0\le t<\tau.
\]
Letting $t\uparrow\tau$, continuity and the finiteness
of the integral yield
\[
X_j(a,\tau)\ge a_j
\exp\left(-\int_0^\tau
\|\partial_j u_j(s)\|_{L^\infty}\,ds\right)>0.
\]
This rules out a first contact with
$\{x_j=0\}$. Hence $X(H_j,t)\subset H_j$.
Applying the same argument to the backward flow
shows that every point of $H_j$ has its initial
point in $H_j$. Thus $X(H_j,t)=H_j$.
\end{proof}

\subsection{Preservation of the outward coordinate velocities}

\begin{lemma}\label{lem:outward-sign}\leanref{EAS/ClassicalSignFromParity.lean\#L12}
Under the assumptions of Theorem~\ref{thm:pointwise},
\begin{equation}\label{eq:preserved-sign}
x_ju_j(x,t)\ge0,
\qquad j=2,\ldots,n,\quad x\in\R^n,\quad 0\le t<T_*.
\end{equation}
\end{lemma}

\begin{proof}
Fix $j\in\{2,\ldots,n\}$ and $0<T<T_*$. For $x,y\in H_j$,
\[
|x-S_jy|^2-|x-y|^2
=(x_j+y_j)^2-(x_j-y_j)^2
=4x_jy_j>0.
\]
Consequently, since $r\mapsto r^{-\sigma/2}$ is decreasing on $(0,\infty)$,
it follows that
\[
\frac1{|x-y|^\sigma}
-\frac1{|x-S_jy|^\sigma}\ge0,
\qquad x\ne y.
\]
Splitting the $y$ integral into $H_j$ and its reflection gives
\begin{equation}\label{eq:halfspace-equation}
(\partial_t+u\cdot\nabla)u_j(x,t)+b(x,t)u_j(x,t)
=\int_{H_j}\left(
\frac1{|x-y|^\sigma}-\frac1{|x-S_jy|^\sigma}
\right)u_j(y,t)\rho(y,t)\,dy.
\end{equation}
All terms are absolutely convergent by \eqref{eq:convolution-full}.
Moreover,
\begin{equation}\label{eq:coefficient-bound}
\begin{aligned}
0
&\le \int_{H_j}\left(
\frac1{|x-y|^\sigma}-\frac1{|x-S_jy|^\sigma}
\right)\rho(y,t)\,dy\\
&\le \int_{H_j}\frac{\rho(y,t)}{|x-y|^\sigma}\,dy\\
&\le \int_{\R^n}\frac{\rho(y,t)}{|x-y|^\sigma}\,dy
=b(x,t)\le C_T.
\end{aligned}
\end{equation}

Since $u_j=0$ on $\{x_j=0\}$, as proved above in \eqref{eq:velocity-on-hyperplane},
continuity gives
\[
u_j(x,s)\longrightarrow0
\qquad\text{as }x\in H_j\text{ approaches any boundary point}.
\]
Consequently, $\inf_{H_j}u_j(\cdot,s)\le0$. Using \eqref{eq:coefficient-bound}, the right-hand side of
\eqref{eq:halfspace-equation} is bounded below by
$C_T\inf_{H_j}u_j(\cdot,s)$.
Along a trajectory starting at $a\in H_j$, we therefore have
\[
\frac{d}{ds}u_j(X(a,s),s)
+b(X(a,s),s)u_j(X(a,s),s)
\ge C_T\inf_{y\in H_j}u_j(y,s).
\]
Multiplying by the integrating factor
and integrating in time, we obtain
\[
\begin{aligned}
u_j(X(a,t),t)\ge{}&
\mathring u_j(a)
\exp\left(-\int_0^t b(X(a,s),s)\,ds\right)\\
&+C_T\int_0^t
\exp\left(-\int_s^t b(X(a,r),r)\,dr\right)
\inf_{y\in H_j}u_j(y,s)\,ds\\
\ge{}&C_T\int_0^t\inf_{y\in H_j}u_j(y,s)\,ds.
\end{aligned}
\]
The last inequality follows because the initial term
is nonnegative, the exponential lies in $(0,1]$,
and the infimum is nonpositive.
Using $X(H_j,t)=H_j$, we obtain
\[
0\le-\inf_{x\in H_j}u_j(x,t)
\le C_T\int_0^t-\inf_{y\in H_j}u_j(y,s)\,ds.
\]
Since
\[
\left|
\inf_{x\in H_j}u_j(x,t)-\inf_{x\in H_j}u_j(x,s)
\right|
\le
\|u_j(\cdot,t)-u_j(\cdot,s)\|_{L^\infty},
\]
the infimum is continuous in time.
Gronwall's inequality therefore gives
\[
\inf_{x\in H_j}u_j(x,t)=0,
\qquad 0\le t\le T.
\]
Hence $u_j\ge0$ on $H_j$. By oddness, $u_j\le0$
on $\{x_j<0\}$, while $u_j=0$ on $\{x_j=0\}$.
Thus $x_ju_j(x,t)\ge0$ everywhere. Since $j$ and $T$
were arbitrary, the proof is complete.
\end{proof}

\subsection{The identities at the origin}

Set
\begin{equation}\label{eq:ag}
a(t)=\partial_1u_1(0,t),
\qquad g(t)=a(t)+b(0,t).
\end{equation}

\begin{lemma}\label{lem:origin-identities}\leanref{Joint/OriginEndpoint.lean\#L64}
For every $0<T<T_*$, the functions $a(t)$ and $b(0,t)$
belong to $C^1([0,T])$ and
satisfy
\begin{equation}\label{eq:a-identity}
a'(t)=-a(t)^2-b(0,t)a(t)
+\sigma\int_{\R^n}
\frac{y_1u_1(y,t)\rho(y,t)}{|y|^{\sigma+2}}\,dy.
\end{equation}
\begin{equation}\label{eq:b-identity}
\frac{d}{dt}b(0,t)
=-\sigma\int_{\R^n}
\frac{y\cdot u(y,t)\rho(y,t)}{|y|^{\sigma+2}}\,dy.
\end{equation}
Consequently,
\begin{equation}\label{eq:g-identity}
g'(t)+a(t)g(t)
=-\sigma\sum_{j=2}^n\int_{\R^n}
\frac{y_ju_j(y,t)\rho(y,t)}{|y|^{\sigma+2}}\,dy
\le0.
\end{equation}
\end{lemma}

\begin{proof}
Since $u(0,t)=0$ by \eqref{eq:origin-symmetry}, the mean value theorem gives
\[
|u(y,t)|\le\|\nabla u(t)\|_{L^\infty}|y|.
\]
Thus, for $|y|<1$, the absolute integrands in
\eqref{eq:a-identity}--\eqref{eq:b-identity} are bounded by
\begin{equation}\label{eq:origin-integrability}
\frac{|y|\,|u(y,t)|\rho(y,t)}{|y|^{\sigma+2}}
\le\frac{\|\nabla u(t)\|_{L^\infty}\|\rho(t)\|_{L^\infty}}
{|y|^\sigma}.
\end{equation}
This is integrable because $\sigma<n$.

For $|y|\ge1$,  the absolute integrands are bounded by
\begin{equation}\label{eq:far-integrability}
\frac{|y|\,|u(y,t)|\rho(y,t)}{|y|^{\sigma+2}}
\le
\frac{\|u(t)\|_{L^\infty}\rho(y,t)}{|y|^{\sigma+1}}
\le \|u(t)\|_{L^\infty}\rho(y,t).
\end{equation}

Combining these estimates, we obtain
\[
\begin{aligned}
\int_0^T\int_{\R^n}
\frac{|y|\,|u(y,t)|\rho(y,t)}{|y|^{\sigma+2}}\,dy\,dt
\le{}&
\frac{|\mathbb S^{n-1}|}{n-\sigma}
\int_0^T
\|\nabla u(t)\|_{L^\infty}\|\rho(t)\|_{L^\infty}\,dt\\
&+\|\mathring\rho\|_{L^1}
\int_0^T\|u(t)\|_{L^\infty}\,dt
<\infty.
\end{aligned}
\]
The finiteness follows from the uniform bounds on $[0,T]$,
since $T<T_*$. Hence all the integral terms in
\eqref{eq:a-identity}--\eqref{eq:b-identity}
are absolutely integrable in space and time.

\medskip
\noindent\emph{The velocity derivative.}
By Sobolev embedding and \eqref{eq:alignment-gradient-full},
the right-hand side of the equation for $\partial_t u_1$
is continuously differentiable in space. Integrating in time
and differentiating in $x_1$ therefore gives the equation for
$a(t)=\partial_1u_1(0,t)$.

By \eqref{eq:origin-symmetry}, we have
\[
\begin{aligned}
\partial_1(u\cdot\nabla u_1)(0,t)
&=\sum_{k=1}^n
\bigl(\partial_1u_k\,\partial_ku_1
+u_k\partial_1\partial_ku_1\bigr)(0,t)\\
&=\bigl(\partial_1u_1(0,t)\bigr)^2=a(t)^2.
\end{aligned}
\]
Formula \eqref{eq:alignment-gradient-full} gives
\[
\partial_1 A_{\sigma,1}[\rho,u](0,t)
=\sigma\int_{\R^n}
\frac{y_1u_1(y,t)\rho(y,t)}{|y|^{\sigma+2}}\,dy
-a(t)b(0,t),
\]
where $A_{\sigma,1}$ is the first component of $A_\sigma$.
Combining these two equalities proves \eqref{eq:a-identity}.

\medskip
\noindent\emph{The density convolution.}
Let $\chi\in C^\infty(\mathbb R^n)$ be a radial function with
$0\le\chi\le 1$ such that
\[
\chi(y)=
\begin{cases}
0, & |y|\le 1,\\
1, & |y|\ge 2.
\end{cases}
\]
Take $0<2\varepsilon<1<R$ and set
\[
\chi_\varepsilon(y)=\chi(y/\varepsilon),
\qquad
\eta_R(y)=1-\chi(y/R).
\]
By the chain rule,
\[
|\nabla\chi_\varepsilon(y)|\le \frac{C}{\varepsilon},
\qquad
|\nabla\eta_R(y)|\le \frac{C}{R},
\]
where $C=\|\nabla\chi\|_{L^\infty}$. Define
\[
\psi_{\varepsilon,R}(y)
=\chi_\varepsilon(y)\eta_R(y)|y|^{-\sigma}.
\]
Thus, $\psi_{\varepsilon,R}$ agrees with $|y|^{-\sigma}$ on the annulus
$2\varepsilon\le |y|\le R$ and vanishes for $|y|\le\varepsilon$
and for $|y|\ge 2R$.
Testing the continuity equation and integrating in time yields
\begin{equation}\label{eq:truncated-b}
\begin{aligned}
&\int_{\R^n}\psi_{\varepsilon,R}(y)\rho(y,t)\,dy
-\int_{\R^n}\psi_{\varepsilon,R}(y)\mathring\rho(y)\,dy\\
&\qquad=\int_0^t\int_{\R^n}
\nabla\psi_{\varepsilon,R}(y)\cdot u(y,s)\rho(y,s)\,dy\,ds.
\end{aligned}
\end{equation}
For $y\ne 0$, the product rule gives
\[
\begin{aligned}
\nabla\psi_{\varepsilon,R}(y)
={}&-\sigma\chi_\varepsilon(y)\eta_R(y)
       \frac{y}{|y|^{\sigma+2}}\\
 &+\eta_R(y)|y|^{-\sigma}\nabla\chi_\varepsilon(y)
  +\chi_\varepsilon(y)|y|^{-\sigma}\nabla\eta_R(y).
\end{aligned}
\]
We estimate
the contributions of the two cutoff terms at each fixed time $s\in[0,T]$.

Since $u(0,s)=0$ by \eqref{eq:origin-symmetry}, we have
\[
|u(y,s)|\le \|\nabla u(\cdot,s)\|_{L^\infty}|y|\le C_T|y|.
\]
Thus, using the uniform $L^\infty$ bound on $\rho$ and the support
of $\nabla\chi_\varepsilon$, we obtain
\begin{equation}\label{eq:inner-cutoff-error}
\left|\int_{\R^n} \rho\,\eta_R |y|^{-\sigma}
             u\cdot\nabla\chi_\varepsilon\,dy\right|
\le \frac{C_T}{\varepsilon}
    \int_{\varepsilon<|y|<2\varepsilon}|y|^{1-\sigma}\,dy
\le C_T\varepsilon^{n-\sigma}.
\end{equation}
For the outer cutoff, $|y|\ge R$ on the support of
$\nabla\eta_R$. Using the uniform $L^\infty$ bound
on $u$ and conservation of mass, we obtain
\begin{equation}\label{eq:outer-cutoff-error}
\left|\int_{\R^n} \rho\,\chi_\varepsilon |y|^{-\sigma}
             u\cdot\nabla\eta_R\,dy\right|
\le C_T R^{-\sigma-1}
    \int_{R<|y|<2R}\rho(y,s)\,dy
\le C_T R^{-\sigma-1}\|\mathring\rho\|_{L^1}.
\end{equation}
The errors in \eqref{eq:inner-cutoff-error} and
\eqref{eq:outer-cutoff-error} tend to zero uniformly
for $s\in[0,T]$ as $\varepsilon\to0$ and $R\to\infty$,
respectively. Their time integrals therefore vanish
in the limit.

Since $\nabla |y|^{-\sigma}=-\sigma y/|y|^{\sigma+2}$,
the remaining time integral is
\[
-\sigma\int_0^t\int_{\R^n}
\chi_\varepsilon(y)\eta_R(y)
\frac{y\cdot u(y,s)\rho(y,s)}{|y|^{\sigma+2}}\,dy\,ds.
\]
The absolute integrand is bounded by
$\sigma |y|\,|u(y,s)|\rho(y,s)/|y|^{\sigma+2}$,
which is integrable in space and time by the estimates
\eqref{eq:origin-integrability}-\eqref{eq:far-integrability}. Dominated convergence therefore allows us
to remove both cutoffs.

We next show that the truncated integrals of \eqref{eq:truncated-b} at times
$t$ and $0$ converge to $b(0,t)$ and $b(0,0)$,
respectively. For every $s\in[0,T]$, we have
\[
\begin{aligned}
0\le b(0,s)
&-\int_{\R^n}\chi_\varepsilon(y)\eta_R(y)
\frac{\rho(y,s)}{|y|^\sigma}\,dy\\
&=\int_{\R^n}
\bigl(1-\chi_\varepsilon(y)\eta_R(y)\bigr)
\frac{\rho(y,s)}{|y|^\sigma}\,dy\\
&\le
\int_{|y|<2\varepsilon}\frac{\rho(y,s)}{|y|^\sigma}\,dy
+\int_{|y|>R}\frac{\rho(y,s)}{|y|^\sigma}\,dy\\
&\le C_T\varepsilon^{n-\sigma}
+R^{-\sigma}\|\mathring\rho\|_{L^1}
\longrightarrow0.
\end{aligned}
\]
Here we used that both cutoffs equal one on
$\{2\varepsilon\le |y|\le R\}$, together with the
uniform bound on $\rho$ and conservation of mass.

Passing to the limit as $\varepsilon\to0$ and
$R\to\infty$ in \eqref{eq:truncated-b}, we conclude that
\begin{equation}\label{eq:integrated-b}
b(0,t)=b(0,0)-\sigma\int_0^t\int_{\R^n}
\frac{y\cdot u(y,s)\rho(y,s)}{|y|^{\sigma+2}}\,dy\,ds.
\end{equation}
Since the time integrand in \eqref{eq:integrated-b}
belongs to $L^1(0,T)$ due to \eqref{eq:origin-integrability}-\eqref{eq:far-integrability}, the fundamental theorem of
calculus implies that $b(0,\cdot)$ is absolutely
continuous on $[0,T]$.

In fact, to prove that $b(0,\cdot)\in C^1([0,T])$,
we show that the spatial integral in
\eqref{eq:integrated-b} is continuous in time.
We split it into the regions $|y|<\varepsilon$,
$\varepsilon\le|y|\le R$, and $|y|>R$.
The absolute values of the first and third
contributions are bounded by
\[
C_T\varepsilon^{n-\sigma}
\qquad\text{and}\qquad
C_T R^{-\sigma-1}\|\mathring\rho\|_{L^1},
\]
respectively, uniformly in time.
On the fixed annulus $\{\varepsilon\le|y|\le R\}$,
the weight $y/|y|^{\sigma+2}$ is bounded, and
\[
\begin{aligned}
\|u(t)\rho(t)-u(s)\rho(s)\|_{L^1}
\le{}&
\|u(t)-u(s)\|_{L^\infty}\|\rho(t)\|_{L^1}\\
&+\|u(s)\|_{L^\infty}\|\rho(t)-\rho(s)\|_{L^1}
\longrightarrow0
\end{aligned}
\]
as $t\to s$, since
$\rho\in C([0,T];L^1)$ and
$u\in C([0,T];L^\infty)$.
Thus the integral over the annulus is continuous
in time. Since the other two contributions tend
to zero uniformly as $\varepsilon\to0$ and
$R\to\infty$, the full spatial integral is also
continuous in time.
By \eqref{eq:integrated-b}, we conclude that
$b(0,\cdot)\in C^1([0,T])$, and
\eqref{eq:b-identity} holds at every time in $[0,T]$.
\end{proof}

\subsection{Proof of Theorem~\ref{thm:pointwise}}

\begin{proof}[Proof of Theorem~\ref{thm:pointwise}]
By \eqref{eq:initial-condition}, $g(0)<0$.
Multiplying \eqref{eq:g-identity} by
$\exp(\int_0^t a(s)\,ds)$ gives
\[
\frac{d}{dt}\left[
\exp\left(\int_0^t a(s)\,ds\right)g(t)
\right]\le0.
\]
The factor is positive and finite on every compact classical
interval. Hence
\begin{equation}\label{eq:negative-g}
g(t)\le g(0)\exp\left(-\int_0^t a(s)\,ds\right)<0,
\qquad 0\le t<T_*.
\end{equation}
By \eqref{eq:g-identity}, and using
$a(t)=g(t)-b(0,t)$, $b(0,t)\ge0$, and $g(t)<0$,
we obtain
\begin{equation}\label{eq:riccati}
g'(t)\le-a(t)g(t)
=-g(t)^2+b(0,t)g(t)
\le-g(t)^2.
\end{equation}
Division by $g(t)^2>0$ and integration yield
\begin{equation}\label{eq:reciprocal}
\frac{d}{dt}\frac1{-g(t)}
=\frac{g'(t)}{g(t)^2}\le-1,
\qquad
0<\frac1{-g(t)}\le\frac1{-g(0)}-t.
\end{equation}
If $T_*>1/(-g(0))$, taking $t=1/(-g(0))$ in
\eqref{eq:reciprocal} gives $0<1/(-g(t))\le0$,
a contradiction. Hence $T_*\le1/(-g(0))$,
proving \eqref{eq:lifespan}.
The continuation criterion \eqref{eq:continuation-full} and
the velocity maximum principle \eqref{eq:mass-maximum-full} give
\[
\int_0^{T_*}\|\nabla u(t)\|_{L^\infty}\,dt=\infty,
\qquad
\sup_{0\le t<T_*}\|u(t)\|_{L^\infty}
\le\|\mathring u\|_{L^\infty}.
\]

Finally, $a(t)=g(t)-b(0,t)\le g(t)$ because $b(0,t)\ge0$.
Combining this with \eqref{eq:reciprocal}, we obtain
\begin{equation}\label{eq:compression}
\partial_1u_1(0,t)=a(t)\le g(t)
\le \frac{g(0)}{1+tg(0)},\qquad 0\le t<T_*.
\end{equation}
\end{proof}

\begin{remark}
The proof gives an upper bound on the Sobolev lifespan and
a compression estimate at the origin throughout that lifespan.
If the lifespan equals the comparison time $1/(-g(0))$,
\eqref{eq:compression} forces $\partial_1u_1(0,t)\to-\infty$.
If the solution breaks down earlier, the estimate alone does
not identify the location of its first singularity.
It also does not by itself imply $\rho(0,t)\to +\infty$.
Indeed,
\[
\rho(0,t)=\mathring\rho(0)
\exp\left(-\int_0^t\sum_{j=1}^n\partial_j u_j(0,s)\,ds\right),
\]
and \eqref{eq:preserved-sign} implies
$\partial_j u_j(0,t)\ge0$ for $j\ge2$.
\end{remark}

\subsection{Smooth initial data}

\leanref{Joint/GaussianBridge.lean\#L62}Consider the initial data
\begin{equation}\label{eq:Gaussian}
\mathring\rho(x)=\pi^{-n/2}e^{-|x|^2},
\qquad
\mathring u(x)=(-\lambda x_1,c_2x_2,\ldots,c_nx_n)e^{-|x|^2},
\end{equation}
where $\lambda>0$ and $c_j>0$ for $j=2,\ldots,n$.
Both functions are smooth and rapidly decreasing, and
$\mathring\rho$ is strictly positive with unit mass.
The data satisfy the parity and sign assumptions of
Theorem~\ref{thm:pointwise}, and
$\partial_1\mathring u_1(0)=-\lambda$.
Using polar coordinates, we obtain
\begin{align*}
(K*\mathring\rho)(0)
&=\pi^{-n/2}|\mathbb S^{n-1}|
  \int_0^\infty r^{n-1-\sigma}e^{-r^2}\,dr\\
&=\frac{\Gamma((n-\sigma)/2)}{\Gamma(n/2)}.
\end{align*}
Thus the breakdown criterion \eqref{eq:initial-condition} holds
whenever
\begin{equation}\label{eq:Gaussian-threshold}
\lambda>\frac{\Gamma((n-\sigma)/2)}{\Gamma(n/2)}.
\end{equation}

Since $\nabla\cdot\mathring u(0)=-\lambda+\sum_{j=2}^n c_j$,
we may choose $\sum_{j=2}^n c_j>\lambda$ without changing
the threshold~\eqref{eq:Gaussian-threshold}.
Each velocity component is nontrivial, and the values of
$\mathring u$ along the coordinate axes span $\R^n$.
For $n\ge3$, choosing $c_2\ne c_3$ breaks rotational symmetry
in the $(x_2,x_3)$ plane.

Theorem~\ref{thm:local-full-range} gives a unique local solution
for these data. Under \eqref{eq:Gaussian-threshold}, its maximal
lifespan satisfies
\[
T_*\le
\left(
\lambda-\frac{\Gamma((n-\sigma)/2)}{\Gamma(n/2)}
\right)^{-1}
\]
by Theorem~\ref{thm:pointwise}.

\par\medskip\noindent\textbf{Acknowledgments.}
The author was supported by MICIU/AEI/10.13039/501100011033
through grant PID2024-158418NB-I00 and the Ram\'on y Cajal grant
RYC2021-030970-I. The latter was co-funded by the European Union
NextGenerationEU/PRTR.

\par\medskip\noindent\textbf{Use of AI-assisted tools.}
OpenAI Codex and Open Math OS assisted with the Lean formalization
and its verification. OpenAI Codex also assisted with the literature
search and manuscript preparation.

\par\medskip\noindent\textbf{Formal verification.}
The main results, including the Gaussian examples, have been
formalized in Lean~4.36.0 using Mathlib and PDEAtlas. The source
code and instructions for reproducing the verification are available
in~\cite{EASLean}. Clickable Lean logos in the right margin link
to the corresponding formal statements.

\end{document}